\documentclass[11pt]{amsart}

\usepackage[utf8]{inputenc}
\usepackage[T1]{fontenc}
\usepackage{microtype}
\usepackage{amsmath}
\usepackage{amsthm}
\usepackage{amssymb}
\usepackage{mathrsfs}
\usepackage{booktabs}
\usepackage{enumitem}
\usepackage{xcolor}
\usepackage{tikz}
\usetikzlibrary{arrows.meta,calc}
\usepackage{caption}
\definecolor{figteal}{HTML}{0F766E}
\definecolor{figcoral}{HTML}{C2410C}
\definecolor{figblue}{HTML}{0369A1}
\usepackage{lineno}

\usepackage[marginratio=1:1,height=8in,width=6in,tmargin=1.5in]{geometry}

\usepackage[backref=page]{hyperref}
\hypersetup{
  colorlinks = true,
  urlcolor   = teal,
  linkcolor  = teal,
  citecolor  = teal
}
\usepackage[capitalize,noabbrev]{cleveref}
\usepackage[color=teal!70!white, bordercolor=teal, textsize=tiny, textwidth=2.1cm, obeyFinal]{todonotes}
\definecolor{lime}{HTML}{A6CE39}
\DeclareRobustCommand{\orcidicon}{%
    \begin{tikzpicture}
    \draw[lime, fill=lime] (0,0)
    circle [radius=0.13]
    node[white] {{\fontfamily{qag}\selectfont \tiny ID}};
    \draw[white, fill=white] (-0.08,0.095)
    circle [radius=0.006];
    \end{tikzpicture}%
    \hspace{-1mm}%
}

\newtheorem{theorem}{Theorem}[section]
\newtheorem{proposition}[theorem]{Proposition}
\newtheorem{lemma}[theorem]{Lemma}

\theoremstyle{definition}
\newtheorem{definition}[theorem]{Definition}
\newtheorem{example}[theorem]{Example}

\theoremstyle{remark}
\newtheorem{remark}[theorem]{Remark}

\newcommand{\R}{\mathbf{R}}
\newcommand{\E}{\mathbf{E}}

\DeclareMathOperator{\Ric}{Ric}
\DeclareMathOperator{\Ent}{Ent}
\DeclareMathOperator{\Vol}{Vol}
\DeclareMathOperator{\Deg}{Deg}
\DeclareMathOperator{\CD}{\mathsf{CD}}
\DeclareMathOperator{\LSI}{LSI}
\DeclareMathOperator{\Cut}{Cut}
\DeclareMathOperator{\osc}{osc}

\begin{document}

\title[Hypercontractivity versus vanishing of Bakry--\'Emery curvature]{Continuous hypercontractivity versus vanishing of Bakry--\'Emery curvature of polytopal graphs}

\author[P.~Su\'arez-Serrato]{P.~Su\'arez-Serrato\,\href{https://orcid.org/0000-0002-1138-0921}{\orcidicon}}
\date{\today}

\address{University of California, Santa Barbara, Anisq'Oyo - Isla Vista, California}

\address{{\it on leave from:} Instituto de Matem\'aticas, Universidad Nacional Aut\'onoma de M\'exico UNAM, Mexico Tenochtitlan}

\begin{abstract}
We prove that projecting the $1$-skeleton of a convex $N$-polytope ($N \ge 3$) radially onto~$S^{N-1}$ yields a continuous logarithmic Sobolev inequality and a hypercontractive diffusion. 
In contrast, we show that iteratively subdivided icosahedra satisfy this inequality uniformly with bounded vertex degree while their combinatorial diameters diverge. 
We present examples of simple convex $N$-polytopes for every $N \ge 3$ whose $1$-skeleta are products of cycles and hypercubes with zero discrete Bakry--\'Emery curvature.
\end{abstract}

\maketitle

\section{Introduction}
\label{sec:intro}

Bounding the combinatorial diameter~$\Delta(G)$ of the $1$-skeleton~$G$ of a convex $N$-polytope in terms of its dimension~$N$ and number of facets is a central problem in discrete geometry, motivated by the Hirsch conjecture and its polynomial counterpart. 
One geometric approach to combinatorial diameter bounds is the discrete Bonnet--Myers theorem of Liu, M\"unch, and Peyerimhoff~\cite[Corollary~2.2]{LiuMunchPeyerimhoff:18}, which bounds the combinatorial diameter of a connected graph in terms of its maximal vertex degree and a strictly positive discrete Bakry--\'Emery curvature lower bound. 
This paper investigates whether projecting a polytopal graph onto a positively curved sphere can supply such curvature bounds, and shows that continuous spherical hypercontractivity and discrete Bakry--\'Emery curvature diverge sharply.

Let $P \subset \R^N$ ($N \ge 3$) be a finite convex $N$-polytope enclosing the origin, and let $G = (V, E)$ be its $1$-skeleton. 
We project~$G$ radially onto the unit $(N - 1)$-sphere $S^{N-1} \subset \R^N$ by sending each vertex $v \in V$ to $v/\|v\|$ and replacing each edge with the minimizing great-circle arc connecting its endpoints.
Associated with this spherical embedding is the squared distance potential $V(x) := \frac{1}{2} d(x, G)^2$, where $d$ denotes the intrinsic Riemannian distance on~$S^{N-1}$, together with the normalized weighted probability measure $d\nu := Z^{-1} e^{-V(x)}\,d\Vol$.

On the positive side, we separate the global functional inequalities from the pointwise differential curvature criterion (\cref{sec:hessian}).
Because $V$ is a pointwise minimum of smooth squared distances to vertices and edges, its distributional Hessian carries a negative singular mass across the cut locus~$\Cut(G)$, preventing a direct global application of the smooth Bakry--\'Emery theorem~\cite[Theorem~2]{OttoVillani:00}.
Nevertheless, viewing $d\nu$ as a bounded perturbation of the uniform measure on~$S^{N-1}$ and applying the Holley--Stroock perturbation lemma~\cite{HolleyStroock:87} together with Gross's equivalence~\cite{Gross:75} and Otto and Villani's perturbation corollary~\cite[Corollary~2.2]{OttoVillani:00}, we obtain a global continuous logarithmic Sobolev inequality $\LSI(\tilde{\rho})$, hypercontractivity, and Talagrand's quadratic transportation inequality $T(\tilde{\rho})$ for every convex $N$-polytope ($N \ge 3$), with constant $\tilde{\rho} = (N - 2)e^{-R_{\max}^2/2} > 0$, where $R_{\max} := \max_{x \in S^{N-1}} d(x, G)$ (\cref{thm:global-lsi}).
On the regular open set $S^{N-1} \setminus \Cut(G)$, our Jacobi-field analysis shows that the Bakry--\'Emery Ricci tensor $\Ric_V := \Ric + \nabla^2 V$ is strictly positive if and only if $R_{\max} \tan R_{\max} < N - 2$.

We then analyze how embedding geometry determines this pointwise threshold (\cref{sec:simplices-adversarial,sec:magnetic-flow}).
When $N = 3$, the regular tetrahedron on~$S^2$ fails $R_{\max} \tan R_{\max} < 1$, whereas the remaining four Platonic solids satisfy it. In dimensions $N \ge 4$, a geometric distinction emerges between the $(N - 2)$-skeleton (facet ridges) and the $1$-skeleton~$G$: for the regular $N$-simplex inscribed in~$S^{N-1}$, the facet-ridge inradius satisfies $R_{\mathrm{ridge}} \tan R_{\mathrm{ridge}} < N - 2$ for every $N \ge 4$, whereas the maximal distance to the $1$-skeleton satisfies $R_{\mathrm{edge}} \tan R_{\mathrm{edge}} > N - 2$ in every dimension $N \ge 3$ (\cref{prop:simplex-dim}). Moreover, linear deformations of any convex $N$-polytope produce radial embeddings whose edge-length ratios diverge and whose maximal facet inradii approach $\pi/2$, breaking the pointwise threshold in every dimension (\cref{prop:adversarial}).
To regularize spherical embeddings, we analyze the negative gradient flow of the Riesz $s$-energy on~$(S^{N-1})^V$, prove convergence of every trajectory to a unique stationary configuration via the \L ojasiewicz inequality (\cref{prop:flow-convergence}), and show that, when $s > N - 1$, global minimizers of the Riesz $s$-energy achieve $R_{\max} \tan R_{\max} < N - 2$ and drive $\tilde{\rho} \to N - 2$ as $V \to \infty$ (\cref{thm:uniformized-be}).

On the negative side, we establish two obstructions separating continuous and discrete curvature.
First, iteratively subdividing the regular icosahedron on~$S^2$ yields a sequence of bounded-degree triangulations whose continuous logarithmic Sobolev constants remain uniformly bounded below (approaching~$1$) while their combinatorial diameters diverge.
Thus no combinatorial Bonnet--Myers bound follows from the continuous inequality alone (\cref{prop:refinement-counterexample}).
Second, working with the unweighted graph Laplacian~$L_G$, we show that although the $N$-simplex and the $N$-dimensional hypercube have strictly positive discrete Bakry--\'Emery curvature, for every $N \ge 3$ the product of a $k$-gon ($k \ge 6$) with an $(N - 2)$-dimensional hypercube is a simple finite convex $N$-polytope whose $1$-skeleton has zero discrete Bakry--\'Emery curvature (\cref{thm:zero-be-polytope}).

In recent work~\cite{SuarezSerrato:26}, we examined the spectral implications of convex polytopes having non-negative Alexandrov curvature, transferring continuum bounds to the spectral gap of their $1$-skeleta.
Whereas that metric transfer yields spectral-gap estimates controlled by geometric distortion, the results here show that unweighted polytopal graphs need not have positive discrete Bakry--\'Emery curvature.

\medskip 
This paper is organized as follows.
Section~\ref{sec:background} reviews continuous Bakry--\'Emery calculus, the discrete chain-rule obstruction, competing notions of discrete Ricci curvature, and recent bounds linking discrete curvature to hypercontractivity.
Section~\ref{sec:hessian} computes the Hessian of the spherical distance potential on~$S^{N-1}$ for faces of arbitrary dimension, derives the pointwise threshold $R_{\max} \tan R_{\max} < N - 2$, proves the unconditional global $\LSI$ and Talagrand bounds via Holley--Stroock and Otto--Villani, and evaluates the five Platonic solids on~$S^2$.
Section~\ref{sec:simplices-adversarial} compares the $1$-skeleton and $(N - 2)$-skeleton of regular $N$-simplices across dimensions and constructs linear adversarial embeddings. Section~\ref{sec:magnetic-flow} studies the Riesz $s$-energy gradient flow, establishes trajectory convergence, and derives the asymptotic covering bound for global Riesz $s$-energy minimizers when $s > N - 1$.
Section~\ref{sec:obstruction-continuous-lsi} constructs the subdivided icosahedron sequence to show that continuous logarithmic Sobolev inequalities do not control combinatorial diameter.
Section~\ref{sec:discrete-counterexample} develops the discrete Bakry--\'Emery framework for simple convex $N$-polytopes, evaluates the simplex and hypercube, constructs the $N$-dimensional family with vanishing curvature, and discusses local topological expansion and weak transport inequalities. 
Appendix~\ref{app:logical-chain} summarizes the logical implications separating the pointwise Bakry--\'Emery criterion from the global perturbation chain.

\subsection*{Creative Statement}
This paper was motivated by a conjecture posed by the author to Jes\'us De~Loera at the Mathematics and Machine Learning workshop held at Caltech in December 2023.
The work on this manuscript started at that time.
All mathematical results, proof strategies, and geometric constructions were conceived and directed by the author, who assumes full responsibility for the manuscript. 

\subsection*{Methodology}
During manuscript preparation, the author used Google Gemini models (Pro 3.1 in May 2026, and Neon Extra High via Antigravity in December 2026) under direct human supervision as auxiliary tools to refine intermediate exposition and check technical details.
All outputs were edited, rewritten, and validated by the author.

\subsection*{Acknowledgments}
The author thanks the entire Max Planck Institute for Mathematics in Bonn for its welcoming hospitality, excellent working environment, and support through a research grant.
The author is also grateful to K.-T.~Sturm for conversations on the topics and ideas in this paper.

\section{Background on hypercontractivity and discrete curvature}
\label{sec:background}

To place our spherical and combinatorial results in context, we recall the continuous Bakry--\'Emery framework, the algebraic obstruction that arises on finite graphs, and the discrete curvature paradigms developed to address it.

\subsection{Hypercontractivity and the logarithmic Sobolev inequality}
\label{subsec:hypercontractivity}

The study of convergence to equilibrium for Markov processes is closely tied to functional inequalities, notably Poincar\'e and logarithmic Sobolev inequalities.
In~1973, Nelson~\cite{Nelson:73} proved that the Ornstein--Uhlenbeck semigroup is hypercontractive with respect to the Gaussian measure: it maps $L^p$ into $L^q$ for $1 < p < q < \infty$ in finite time.
Then, in~1975, Gross~\cite{Gross:75} showed that hypercontractivity is infinitesimally equivalent to a static functional inequality.
Specifically, for a Markov semigroup~$P_t$ with invariant probability measure~$\pi$ and Dirichlet form~$\mathcal{E}(f, f)$, the semigroup satisfies the norm bound $\|P_t f\|_q \le \|f\|_p$ whenever $q(t) \le 1 + (p - 1)e^{ct}$ (with $c$ proportional to $\alpha_{\mathrm{LSI}}$) if and only if the system satisfies the \emph{standard logarithmic Sobolev inequality} ($\LSI$),
\begin{equation}
\label{eq:standard-lsi}
    \alpha_{\mathrm{LSI}} \Ent_\pi(f^2) \le 2\,\mathcal{E}(f, f),
\end{equation}
where $\alpha_{\mathrm{LSI}} > 0$ is the log-Sobolev constant and the entropy functional of a non-negative function~$g$ is defined by
\begin{equation*}
    \Ent_\pi(g) := \E_\pi[g \log g] - \E_\pi[g] \log \E_\pi[g].
\end{equation*}
Whereas a Poincar\'e inequality controls only $L^2$ variance decay, a logarithmic Sobolev inequality implies $L^p$-to-$L^q$ smoothing and concentration of measure.

\subsection{Continuous Bakry--\'Emery calculus}
\label{subsec:continuous-be}

Verifying~\eqref{eq:standard-lsi} directly from its variational definition is difficult because it requires bounding the ratio of Dirichlet energy to entropy over all test functions.
In~1985, Bakry and \'Emery~\cite{BakryEmery:85} deduced logarithmic Sobolev inequalities from local geometric data via the generator~$L$ of a Markov diffusion semigroup.
Let $f$ and $g$ be sufficiently smooth functions. We define the \emph{carr\'e du champ} operator~$\Gamma$ and the \emph{iterated carr\'e du champ} operator~$\Gamma_2$ by
\begin{align}
    \Gamma(f, g) &:= \frac{1}{2}\bigl(L(fg) - fLg - gLf\bigr), \label{eq:cont-gamma} \\
    \Gamma_2(f, g) &:= \frac{1}{2}\bigl(L\Gamma(f, g) - \Gamma(f, Lg) - \Gamma(Lf, g)\bigr). \label{eq:cont-gamma2}
\end{align}
On a Riemannian manifold~$(M, g)$ with generator $L = \Delta_g - \nabla V \cdot \nabla$, where $\Delta_g$ is the Laplace--Beltrami operator and $V \in C^2(M)$ is a potential, we have $\Gamma(f, f) = \|\nabla f\|^2$, and the Bochner--Weitzenb\"ock formula~\cite{Bochner:46, Petersen:16} yields
\begin{equation}
\label{eq:bochner}
    \Gamma_2(f, f) = \|\nabla^2 f\|^2 + (\Ric + \nabla^2 V)(\nabla f, \nabla f).
\end{equation}
Bakry and \'Emery abstracted~\eqref{eq:bochner} into the \emph{curvature-dimension condition} $\CD(K, \mathcal{N})$: a generator~$L$ satisfies $\CD(K, \mathcal{N})$ for $K \in \R$ and $\mathcal{N} \in [1, \infty]$ if, for all smooth functions~$f$,
\begin{equation}
\label{eq:cd-kn}
    \Gamma_2(f, f) \ge K\Gamma(f, f) + \frac{1}{\mathcal{N}}(Lf)^2.
\end{equation}
When $\mathcal{N} = \infty$, inequality~\eqref{eq:cd-kn} simplifies to $\Gamma_2(f, f) \ge K\Gamma(f, f)$. Whenever a smooth diffusion generator satisfies $\CD(K, \infty)$ with $K > 0$, integrating along the heat semigroup implies~\eqref{eq:standard-lsi} with constant bounded below by~$K$, and hence yields hypercontractivity~\cite{BakryEmery:85} (see also Otto and Villani~\cite[Theorem~2]{OttoVillani:00}).

\subsection{The discrete chain-rule obstruction}
\label{subsec:chain-rule-obstruction}

The algebraic definitions~\eqref{eq:cont-gamma} and~\eqref{eq:cont-gamma2} apply verbatim to the discrete Laplacian of a finite graph $G = (V, E)$.
However, the continuous proof of the logarithmic Sobolev inequality relies on the diffusion chain rule
\begin{equation*}
    L(\phi(f)) = \phi'(f)Lf + \phi''(f)\Gamma(f, f)
\end{equation*}
for smooth functions~$\phi$.
Discrete difference operators do not obey this identity: expanding the discrete Laplacian of a nonlinear composition leaves residual cross-terms that obstruct direct differentiation of $\Ent_\pi(P_t f)$ along the heat flow.
In their 1996 survey of logarithmic Sobolev inequalities for finite Markov chains, Diaconis and Saloff-Coste~\cite{DiaconisSaloffCoste:96} observed that the continuous Bakry--\'Emery curvature technique ``seems useless in the finite setting.''

A direct consequence of the failure of the chain rule is the bifurcation of two functional inequalities that coincide for continuous diffusions:
\begin{enumerate}
    \item The \emph{standard logarithmic Sobolev inequality} ($\LSI$), $\alpha_{\mathrm{LSI}}\Ent_\pi(f^2) \le 2\,\mathcal{E}(f, f)$, remains equivalent to Gross's $L^p$-to-$L^q$ hypercontractivity.
    \item The \emph{modified logarithmic Sobolev inequality} ($\mathrm{MLSI}$), $\rho\Ent_\pi(f) \le \mathcal{E}(f, \log f)$, controls exponential decay of relative entropy.
\end{enumerate}
On finite graphs, the standard $\LSI$ implies the $\mathrm{MLSI}$, but the converse fails in general.

\subsection{Discrete curvature paradigms}
\label{subsec:discrete-paradigms}

Four main notions of Ricci curvature have been developed on finite graphs and cell complexes.
\begin{enumerate}
    \item \emph{Discrete Bakry--\'Emery curvature.} At a vertex~$x$ of a locally finite graph~$G$, the curvature function $\mathcal{K}_{G,x}(\mathcal{N})$ is the supremum of all~$K$ satisfying the discrete $\CD(K, \mathcal{N})$ inequality at~$x$. Cushing, Liu, and Peyerimhoff~\cite{CushingLiuPeyerimhoff:20} reformulated $\mathcal{K}_{G,x}(\mathcal{N})$ via Schur complements of a localized curvature matrix~$Q(x)$, established a product formula for Cartesian products $G_1 \times G_2$, and proved that $\mathcal{K}_{G,x}(\mathcal{N})$ is concave and non-decreasing in~$\mathcal{N}$.
    \item \emph{Ollivier--Ricci curvature.} Proposed by Ollivier~\cite{Ollivier:09}, this optimal-transport notion compares one-step transition distributions from adjacent vertices~$x$ and~$y$ in the $1$-Wasserstein distance~$W_1$:
    \begin{equation*}
        \kappa_{\mathrm{Oll}}(x, y) := 1 - W_1\bigl(P(x, \cdot), P(y, \cdot)\bigr).
    \end{equation*}
    Computing $\kappa_{\mathrm{Oll}}$ reduces to a linear program, and a positive lower bound implies a Poincar\'e spectral gap, though its link to nonlinear entropy inequalities is weaker.
    \item \emph{Erbar--Maas entropic Ricci curvature.} Introduced by Erbar and Maas~\cite{ErbarMaas:12} (and independently by Mielke), this framework defines a discrete $2$-Wasser\-stein metric~$W_2$ on probability distributions so that the heat flow is the gradient flow of relative entropy.
Lower curvature bounds correspond to $\lambda$-convexity of entropy along $W_2$-geodesics and directly imply the $\mathrm{MLSI}$, although computing discrete $W_2$-geodesics is generally tractable only on symmetric graphs such as hypercubes or Bernoulli--Laplace models.
    \item \emph{Forman--Ricci curvature.} Introduced by Forman~\cite{Forman:03} through a combinatorial Bochner--Weitzenb\"ock decomposition of the Hodge Laplacian on CW complexes, this edge-based curvature depends purely on local incidence counts of neighboring vertices, edges, and $2$-cells.
    On convex polytopes, De Loera, Eddy, Robertson, and Samper~\cite{DeLoeraEddyRobertsonSamper:26} proved that everywhere-positive Forman--Ricci curvature is sharply restricted in low dimensions: there exist only finitely many Forman--Ricci-positive $3$- and $4$-polytopes (and finitely many simplicial $5$-polytopes), whereas infinite families appear in every fixed dimension $N \ge 6$.
    These finiteness results complement our discrete Bakry--\'Emery analysis in \cref{sec:discrete-counterexample}, where symmetric families such as $N$-simplices and $N$-dimensional hypercubes have positive Bakry--\'Emery curvature in every dimension, yet simple convex $N$-polytopes with zero Bakry--\'Emery curvature also exist in every dimension $N \ge 3$ (\cref{thm:zero-be-polytope}).
\end{enumerate}

Table~\ref{tab:curvature-paradigms} compares these four discrete curvature paradigms.

\begin{table}[htbp]
\centering
\caption{Comparison of discrete curvature paradigms on finite graphs and cell complexes.}
\label{tab:curvature-paradigms}
\footnotesize
\setlength{\tabcolsep}{4pt}
\begin{tabular}{@{}p{2.0cm}p{3.1cm}p{2.9cm}p{3.2cm}@{}}
\toprule
\textbf{Paradigm} & \textbf{Mechanism} & \textbf{Direct consequence} & \textbf{Link to hypercontractivity / polytopes} \\
\midrule
Bakry--\'Emery & $\Gamma_2(f,f) \ge K\Gamma(f,f)$ (operator algebra) & Spectral, finiteness, and diameter bounds & Yields standard $\LSI$ up to a $\log d$ sparsity factor~\cite{SalezYoussef:25} \\
\addlinespace
Ollivier--Ricci & $1$-Wasserstein distance~$W_1$ (optimal transport) & Spectral gap and $L^1$ mixing bounds & Fails universal $\kappa/\log d$ lower bound~\cite{Munch:25} \\
\addlinespace
Erbar--Maas & Entropy convexity along discrete $W_2$-geodesics & Modified log-Sobolev inequality ($\mathrm{MLSI}$) & Controls entropy decay, but intractable on asymmetric graphs \\
\addlinespace
Forman--Ricci & Combinatorial Bochner--Weitzenb\"ock on cell complexes~\cite{Forman:03} & Homological and degree-incidence constraints & Only finitely many positive $3$- and $4$-polytopes~\cite{DeLoeraEddyRobertsonSamper:26} \\
\bottomrule
\end{tabular}
\end{table}

\subsection{Modified inequalities, intrinsic regularity, and geometric bounds}
\label{subsec:recent-progress}

Several analytical developments clarified how discrete Bakry--\'Emery curvature controls entropy decay and hypercontractivity.
Caputo, Dai Pra, and Posta~\cite{CaputoDaiPraPosta:09} introduced discrete Bochner-type inequalities under a $c$-log-concavity hypothesis to prove the $\mathrm{MLSI}$ for birth-and-death chains, zero-range processes, and Bernoulli--Laplace models.
Building on this approach, J\"ungel and Yue~\cite{JungelYue:17} derived discrete Beckner inequalities for $\Phi$-entropies, interpolating between the Poincar\'e inequality ($p = 2$) and the $\mathrm{MLSI}$ ($p \to 1$).
Subsequent work also showed that finite Markov semigroups with non-positive Ricci curvature lower bounds still admit an $\mathrm{MLSI}$ when combined with finite $L^\infty$-mixing time estimates (for instance, from a spectral gap and finite Varopoulos dimension).

Salez and Youssef~\cite{SalezYoussef:25} analyzed the variational formulation of the standard $\LSI$,
\begin{equation*}
    \alpha_{\mathrm{LSI}} = \inf_{f > 0} \frac{\mathcal{E}(\sqrt{f}, \sqrt{f})}{\Ent_\pi(f)}
\end{equation*}
and proved that extremizers on any finite reversible Markov chain have log-Lipschitz constant bounded by $O(\log d)$, where $d$ is the inverse of the smallest non-zero transition probability.
Using this intrinsic regularity to bound the discrete chain-rule error, they established the lower bound
\begin{equation}
\label{eq:salez-youssef}
    \alpha_{\mathrm{LSI}} \ge C \frac{\kappa}{\log d},
\end{equation}
where $\kappa$ is the discrete Bakry--\'Emery curvature lower bound and $C > 0$ is a universal constant independent of the state-space size~\cite{SalezYoussef:25}.
The same regularity reconciles the standard $\LSI$ and $\mathrm{MLSI}$ constants up to the sparsity factor $\log d$. In discrete time, one-step hypercontractivity $\|T\|_{p \to q} \le 1$ ($1 \le p \le q$) also implies a static one-step entropy contraction $H(\mu T \mid \pi) \le (p/q) H(\mu \mid \pi)$ without requiring reversibility or continuous semigroups.

Salez and Youssef conjectured that~\eqref{eq:salez-youssef} might remain valid with Ollivier--Ricci curvature $\kappa_{\mathrm{Oll}}$ in place of~$\kappa$. M\"unch~\cite{Munch:25} disproved this conjecture using a family of birth-and-death chains of increasing length for which $\kappa_{\mathrm{Oll}}$ stays bounded away from zero and $\log d$ remains constant, while $\alpha_{\mathrm{LSI}}$ decays exponentially to zero.
Thus the $\Gamma_2$ algebraic structure plays a specific role in controlling standard hypercontractivity.

Beyond functional inequalities, discrete Bakry--\'Emery curvature implies global geometric and spectral estimates on graphs, including the discrete Bonnet--Myers diameter bounds of Liu, M\"unch, and Peyerimhoff~\cite{LiuMunchPeyerimhoff:18} (both degree-dependent bounds under $\CD(K, \infty)$ and degree-independent bounds under $\CD(K, \mathcal{N})$), as well as discrete Lichnerowicz eigenvalue estimates, Harnack inequalities, and Buser-type bounds.

\section{Spherical distance potentials, Bakry--\'Emery curvature, and global LSIs on \texorpdfstring{$S^{N-1}$}{S(N-1)}}
\label{sec:hessian}

Consider a line segment $E \subset \R^N$.
Its squared Euclidean distance potential $V(x) := \frac{1}{2} d(x, E)^2$ has a zero Hessian eigenvalue in the direction of~$E$, which prevents a direct application of the Bakry--\'Emery criterion~\cite{BakryEmery:85} with a strictly positive constant $\rho > 0$.
We now pass to a finite convex $N$-polytope $P \subset \R^N$ ($N \ge 3$) enclosing the origin, radially projected onto the unit $(N - 1)$-sphere $S^{N-1} \subset \R^N$.
We compute the Hessian of the squared spherical distance potential to any $k$-skeleton of~$P$ (in particular the $1$-skeleton~$G$ and the $(N - 2)$-skeleton~$\mathcal{S}_{N-2}$ of facet boundaries), identify the exact cut-locus obstruction to smooth global Bakry--\'Emery curvature, and prove unconditional global logarithmic Sobolev, hypercontractivity, and Talagrand inequalities.

\subsection{Spherical framework and distance to a \texorpdfstring{$k$}{k}-dimensional face}
\label{subsec:face-hessian}

Let $S^{N-1} \subset \R^N$ ($N \ge 3$) be the unit $(N - 1)$-sphere with constant sectional curvature~$1$ and spherical metric~$g$.
Its Ricci curvature tensor is constant and isotropic, namely $\Ric = (N - 2)g$.
Let $d$ denote the intrinsic Riemannian distance on~$S^{N-1}$.
Let $\mathcal{S} \subset S^{N-1}$ be a closed spherical subcomplex formed by radially projecting a skeleton of~$P$ (such as the $1$-skeleton~$G$ or the $(N - 2)$-skeleton~$\mathcal{S}_{N-2}$), and define the potential
\begin{equation}
\label{eq:potential}
    V(x) := \frac{1}{2} d(x, \mathcal{S})^2,
\end{equation}
the normalized weighted probability measure $d\nu := Z^{-1} e^{-V(x)}\,d\Vol$, and the Bakry--\'Emery Ricci tensor $\Ric_V := \Ric + \nabla^2 V$ wherever $V$ is twice differentiable.

Let $F \subset S^{N-1}$ be the radial projection of a $k$-face of~$P$ ($0 \le k \le N - 2$), which lies in a totally geodesic $k$-sphere $S^k \subset S^{N-1}$. Set $r(x) := d(x, F)$.

\begin{lemma}[Hessian of the distance to a vertex or totally geodesic $k$-face]
\label{lem:face-hessian}
Let $0 \le k \le N - 2$, and let $x \in S^{N-1}$ be a point with $0 < r(x) < \pi/2$ whose closest point~$p \in F$ lies in the relative interior of the $k$-face~$F$. Then the Hessian $\nabla^2 r$ at~$x$ has the following eigenvalues:
\begin{enumerate}[label=(\textit{\roman*})]
    \item $0$ with multiplicity~$1$, in the radial direction~$\nabla r$.
    \item $-\tan r$ with multiplicity~$k$, in the $k$ longitudinal directions obtained by parallel transport from $T_p F$.
    \item $\cot r$ with multiplicity $N - 2 - k$, in the remaining transverse directions orthogonal to both the radial and longitudinal subspaces.
\end{enumerate}
In particular, for a vertex $P_0 \in S^{N-1}$ ($k = 0$), on the complement of~$P_0$ and its antipode,
\begin{equation}
\label{eq:vertex-hessian}
    \nabla^2 d_{P_0} = \cot(d_{P_0})\bigl(g - \nabla d_{P_0} \otimes \nabla d_{P_0}\bigr),
\end{equation}
with eigenvalues $0$ (multiplicity~$1$) and $\cot(d_{P_0})$ (multiplicity $N - 2$).
\end{lemma}

\begin{proof}
Let $\gamma \colon [0, r] \to S^{N-1}$ be the unit-speed minimizing geodesic connecting $p = \gamma(0)$ to $x = \gamma(r)$, where $r = r(x) < \pi/2$.
As $p$ minimizes the distance to~$F$ and lies in the relative interior of~$F$, the geodesic~$\gamma$ meets~$F$ orthogonally at~$p$.
Choose an orthonormal frame $\{e_1(t), \dots, e_{N-1}(t)\}$ parallel along~$\gamma$ such that $e_1(t) = \dot{\gamma}(t)$, the vectors $e_2(0), \dots, e_{k+1}(0)$ span $T_p F$, and $e_{k+2}(0), \dots, e_{N-1}(0)$ span the orthogonal complement of $\R\dot{\gamma}(0) \oplus T_p F$ in $T_p S^{N-1}$.

First, because $\nabla r(x) = e_1(r)$ and $r$ measures arc length along~$\gamma$, we have $\nabla_{\nabla r} \nabla r = 0$, so the radial second derivative vanishes: $\nabla^2 r(e_1, e_1) = 0$.

Second, for each longitudinal index $2 \le j \le k + 1$, let $p_j(u)$ be a unit-speed geodesic in~$F$ with $p_j(0) = p$ and $p_j'(0) = e_j(0)$, and vary~$\gamma$ through normal geodesics emanating from~$F$ along~$p_j(u)$. The resulting variation field $J_j(t)$ is a Jacobi field along~$\gamma$ satisfying $J_j(0) = e_j(0)$ and $J_j'(0) = \nabla_{e_j} e_1(0) = 0$, because $F$ is totally geodesic and its second fundamental form vanishes. On the unit sphere~$S^{N-1}$, the Jacobi equation $J_j''(t) + J_j(t) = 0$ has unique solution $J_j(t) = \cos(t)\,e_j(t)$, so
\begin{equation*}
    \nabla^2 r(e_j, e_j) = \frac{\langle J_j'(r), J_j(r) \rangle}{\|J_j(r)\|^2} = \frac{-\sin(r)\cos(r)}{\cos^2(r)} = -\tan r.
\end{equation*}

Third, for each transverse index $k + 2 \le j \le N - 1$, varying~$\gamma$ through geodesics emanating from the fixed point~$p$ in the plane spanned by $e_1(0)$ and $e_j(0)$ produces the Jacobi field $J_j(t) = \sin(t)\,e_j(t)$ with $J_j(0) = 0$. Its logarithmic derivative yields the shape-operator eigenvalue
\begin{equation*}
    \nabla^2 r(e_j, e_j) = \frac{\langle J_j'(r), J_j(r) \rangle}{\|J_j(r)\|^2} = \frac{\cos(r)\sin(r)}{\sin^2(r)} = \cot r.
\end{equation*}
Notice that the off-diagonal terms vanish in this orthonormal frame, so the eigenvalues of $\nabla^2 r$ are as claimed.
When $k = 0$, the longitudinal subspace is trivial and $g - \nabla d_{P_0} \otimes \nabla d_{P_0}$ is the orthogonal projection onto the $(N - 2)$-dimensional transverse subspace, yielding~\eqref{eq:vertex-hessian}.
\end{proof}

\subsection{Pointwise Bakry--\'Emery curvature and the cut-locus obstruction}
\label{subsec:pointwise-be}

The cut locus (medial axis) $\Cut(\mathcal{S}) \subset S^{N-1}$ of~$\mathcal{S}$ consists of points with more than one minimizing geodesic to~$\mathcal{S}$, together with focal points where $r$ fails to be smooth.
On the open dense set $S^{N-1} \setminus \Cut(\mathcal{S})$ of regular points, the chain rule gives $\nabla^2 V = \nabla r \otimes \nabla r + r\,\nabla^2 r$.
Applying \cref{lem:face-hessian} to the closest $k$-face~$F$ ($0 \le k \le N - 2$) yields the eigenvalues of $\nabla^2 V$ at any regular point $x \in S^{N-1} \setminus \Cut(\mathcal{S})$ with $r = d(x, \mathcal{S}) < \pi/2$:
\begin{equation}
\label{eq:hessian-V-eigs}
    \lambda(\nabla^2 V) = \bigl\{1,\ \underbrace{-r\tan r, \dots, -r\tan r}_{k\text{ times}},\ \underbrace{r\cot r, \dots, r\cot r}_{N - 2 - k\text{ times}}\bigr\}.
\end{equation}
As $0 \in \operatorname{int}(P)$, every facet of~$P$ lies in a supporting hyperplane $\{ \langle u, y \rangle = c \}$ with $c > 0$, so its radial projection lies inside an open hemisphere of~$S^{N-1}$. Consequently, $R_{\max}(\mathcal{S}) := \max_{x \in S^{N-1}} d(x, \mathcal{S}) < \pi/2$ holds for every convex $N$-polytope enclosing the origin.

On $[0, \pi/2)$, both $r \cot r > 0$ and $r \tan r \ge 0$, so adding the ambient spherical Ricci curvature $\Ric = (N - 2)g$ to~\eqref{eq:hessian-V-eigs} gives:
\begin{enumerate}
    \item In a vertex region ($k = 0$), $\lambda_{\min}(\Ric_V) = \min\{N - 1, (N - 2) + r\cot r\} \ge N - 2$.
    \item In a $k$-face region ($1 \le k \le N - 2$), the negative longitudinal eigenvalues $-r\tan r$ (reflecting the $\cos r$ shrinkage of equidistant sets to a totally geodesic $S^k$) yield
    \begin{equation}
    \label{eq:ricv-min-eig}
        \lambda_{\min}(\Ric_V) = (N - 2) - r \tan r.
    \end{equation}
\end{enumerate}

\medskip
\noindent\begin{minipage}[t]{0.49\textwidth}
\setlength{\parindent}{12pt}
In particular, on~$S^2$ ($N = 3$) for an edge region ($k = 1$), there are no transverse directions ($N - 2 - k = 0$), so $\nabla^2 V$ has eigenvalues $\{1, -r\tan r\}$ and $\Ric_V$ has minimal eigenvalue $1 - r\tan r$.

Observe that $r \mapsto r \tan r$ is strictly increasing on $[0, \pi/2)$, hence equation~\eqref{eq:ricv-min-eig} yields the sharp pointwise bound on $S^{N-1} \setminus \Cut(\mathcal{S})$:
\begin{equation}
\label{eq:global-rho}
    \rho(\mathcal{S}) := (N - 2) - R_{\max}\tan R_{\max}.
\end{equation}
Here $R_{\max} := R_{\max}(\mathcal{S})$.
Thus $\Ric_V \ge \rho(\mathcal{S})\,g$ holds with $\rho(\mathcal{S}) > 0$ if and only if
\begin{equation}
\label{eq:be-constraint}
    R_{\max}(\mathcal{S}) \tan R_{\max}(\mathcal{S}) < N - 2.
\end{equation}

\begin{remark}[Concave ridge kink across $\Cut(\mathcal{S})$]
\label{rem:cut-locus-kink}
Although~\eqref{eq:be-constraint} guarantees $\Ric_V \ge \rho(\mathcal{S})\,g > 0$ pointwise on the regular set $S^{N-1} \setminus \Cut(\mathcal{S})$, the potential $V(x) = \min_{F \subset \mathcal{S}} \frac{1}{2} d(x, F)^2$ is a pointwise \emph{minimum} of smooth functions.
Along the codimension-$1$ medial axis $\Cut(\mathcal{S})$ inside each spherical facet (\cref{fig:equidistant-kink}), where two distinct faces tie for closest point, $\nabla V$ jumps inward and the distributional Hessian $\nabla^2 V$ acquires a negative singular measure.
Consequently, $V \notin C^2(S^{N-1})$ is not globally semiconvex, so neither Theorem~2 nor the $C^2$ hypothesis of Theorem~1 of Otto and Villani~\cite{OttoVillani:00} applies directly to $\Psi = V$ across $\Cut(\mathcal{S})$.
\end{remark}
\end{minipage}\hfill%
\begin{minipage}[t]{0.48\textwidth}
\vspace{0pt}\centering
\resizebox{\linewidth}{!}{%
\begin{tikzpicture}[>=Stealth, font=\scriptsize, line cap=round, line join=round]
  \node[anchor=west] at (-2.60, 2.16) {\textbf{(a)} Spherical triangle on $S^2$};
  \begin{scope}
    \clip (-2.55,-0.98) rectangle (2.55,1.98);
    \draw[draw opacity=0.25, thin] (0,0) circle (1.900);
    \draw[draw opacity=0.22, densely dotted] (-1.840,-0.192) -- (-1.792,-0.257) -- (-1.729,-0.320) -- (-1.653,-0.381) -- (-1.565,-0.438) -- (-1.464,-0.493) -- (-1.352,-0.543) -- (-1.229,-0.589) -- (-1.097,-0.631) -- (-0.957,-0.668) -- (-0.809,-0.699) -- (-0.655,-0.725) -- (-0.496,-0.746) -- (-0.333,-0.761) -- (-0.167,-0.770) -- (0.000,-0.773) -- (0.167,-0.770) -- (0.333,-0.761) -- (0.496,-0.746) -- (0.655,-0.725) -- (0.809,-0.699) -- (0.957,-0.668) -- (1.097,-0.631) -- (1.229,-0.589) -- (1.352,-0.543) -- (1.464,-0.493) -- (1.565,-0.438) -- (1.653,-0.381) -- (1.729,-0.320) -- (1.792,-0.257) -- (1.840,-0.192);
  \end{scope}
  \fill[figteal, fill opacity=0.14] (-1.344,-0.546) -- (-1.271,-0.574) -- (-1.196,-0.601) -- (-1.117,-0.625) -- (-1.035,-0.648) -- (-0.950,-0.669) -- (-0.863,-0.689) -- (-0.773,-0.706) -- (-0.681,-0.721) -- (-0.587,-0.735) -- (-0.492,-0.746) -- (-0.395,-0.756) -- (-0.297,-0.763) -- (-0.199,-0.769) -- (-0.099,-0.772) -- (0.000,-0.773) -- (0.099,-0.772) -- (0.199,-0.769) -- (0.297,-0.763) -- (0.395,-0.756) -- (0.492,-0.746) -- (0.587,-0.735) -- (0.681,-0.721) -- (0.773,-0.706) -- (0.863,-0.689) -- (0.950,-0.669) -- (1.035,-0.648) -- (1.117,-0.625) -- (1.196,-0.601) -- (1.271,-0.574) -- (1.344,-0.546) -- (1.342,-0.455) -- (1.336,-0.362) -- (1.327,-0.268) -- (1.314,-0.174) -- (1.298,-0.079) -- (1.278,0.017) -- (1.254,0.112) -- (1.227,0.207) -- (1.197,0.301) -- (1.164,0.395) -- (1.127,0.487) -- (1.087,0.578) -- (1.044,0.668) -- (0.998,0.755) -- (0.950,0.841) -- (0.899,0.924) -- (0.845,1.005) -- (0.790,1.083) -- (0.732,1.158) -- (0.672,1.230) -- (0.610,1.298) -- (0.546,1.363) -- (0.481,1.425) -- (0.415,1.482) -- (0.348,1.535) -- (0.279,1.584) -- (0.210,1.629) -- (0.140,1.669) -- (0.070,1.705) -- (0.000,1.736) -- (-0.070,1.705) -- (-0.140,1.669) -- (-0.210,1.629) -- (-0.279,1.584) -- (-0.348,1.535) -- (-0.415,1.482) -- (-0.481,1.425) -- (-0.546,1.363) -- (-0.610,1.298) -- (-0.672,1.230) -- (-0.732,1.158) -- (-0.790,1.083) -- (-0.845,1.005) -- (-0.899,0.924) -- (-0.950,0.841) -- (-0.998,0.755) -- (-1.044,0.668) -- (-1.087,0.578) -- (-1.127,0.487) -- (-1.164,0.395) -- (-1.197,0.301) -- (-1.227,0.207) -- (-1.254,0.112) -- (-1.278,0.017) -- (-1.298,-0.079) -- (-1.314,-0.174) -- (-1.327,-0.268) -- (-1.336,-0.362) -- (-1.342,-0.455) -- (-1.344,-0.546) -- cycle;
  \draw[figcoral, densely dashed, line width=0.8pt] (-1.344,-0.546) -- (-1.276,-0.488) -- (-1.202,-0.427) -- (-1.122,-0.364) -- (-1.038,-0.300) -- (-0.948,-0.234) -- (-0.854,-0.167) -- (-0.756,-0.099) -- (-0.655,-0.030) -- (-0.551,0.038) -- (-0.444,0.106) -- (-0.334,0.174) -- (-0.224,0.241) -- (-0.112,0.307) -- (0.000,0.371);
  \draw[figcoral, densely dashed, line width=0.8pt] (1.344,-0.546) -- (1.276,-0.488) -- (1.202,-0.427) -- (1.122,-0.364) -- (1.038,-0.300) -- (0.948,-0.234) -- (0.854,-0.167) -- (0.756,-0.099) -- (0.655,-0.030) -- (0.551,0.038) -- (0.444,0.106) -- (0.334,0.174) -- (0.224,0.241) -- (0.112,0.307) -- (0.000,0.371);
  \draw[figcoral, densely dashed, line width=0.8pt] (0.000,1.736) -- (0.000,1.679) -- (0.000,1.614) -- (0.000,1.542) -- (0.000,1.463) -- (0.000,1.377) -- (0.000,1.285) -- (0.000,1.186) -- (0.000,1.082) -- (0.000,0.973) -- (0.000,0.860) -- (0.000,0.742) -- (0.000,0.621) -- (0.000,0.497) -- (0.000,0.371);
  \draw[line width=0.85pt] (1.344,-0.546) -- (1.342,-0.455) -- (1.336,-0.362) -- (1.327,-0.268) -- (1.314,-0.174) -- (1.298,-0.079) -- (1.278,0.017) -- (1.254,0.112) -- (1.227,0.207) -- (1.197,0.301) -- (1.164,0.395) -- (1.127,0.487) -- (1.087,0.578) -- (1.044,0.668) -- (0.998,0.755) -- (0.950,0.841) -- (0.899,0.924) -- (0.845,1.005) -- (0.790,1.083) -- (0.732,1.158) -- (0.672,1.230) -- (0.610,1.298) -- (0.546,1.363) -- (0.481,1.425) -- (0.415,1.482) -- (0.348,1.535) -- (0.279,1.584) -- (0.210,1.629) -- (0.140,1.669) -- (0.070,1.705) -- (0.000,1.736);
  \draw[line width=0.85pt] (0.000,1.736) -- (-0.070,1.705) -- (-0.140,1.669) -- (-0.210,1.629) -- (-0.279,1.584) -- (-0.348,1.535) -- (-0.415,1.482) -- (-0.481,1.425) -- (-0.546,1.363) -- (-0.610,1.298) -- (-0.672,1.230) -- (-0.732,1.158) -- (-0.790,1.083) -- (-0.845,1.005) -- (-0.899,0.924) -- (-0.950,0.841) -- (-0.998,0.755) -- (-1.044,0.668) -- (-1.087,0.578) -- (-1.127,0.487) -- (-1.164,0.395) -- (-1.197,0.301) -- (-1.227,0.207) -- (-1.254,0.112) -- (-1.278,0.017) -- (-1.298,-0.079) -- (-1.314,-0.174) -- (-1.327,-0.268) -- (-1.336,-0.362) -- (-1.342,-0.455) -- (-1.344,-0.546);
  \draw[figteal, line width=1.45pt] (-1.344,-0.546) -- (-1.271,-0.574) -- (-1.196,-0.601) -- (-1.117,-0.625) -- (-1.035,-0.648) -- (-0.950,-0.669) -- (-0.863,-0.689) -- (-0.773,-0.706) -- (-0.681,-0.721) -- (-0.587,-0.735) -- (-0.492,-0.746) -- (-0.395,-0.756) -- (-0.297,-0.763) -- (-0.199,-0.769) -- (-0.099,-0.772) -- (0.000,-0.773) -- (0.099,-0.772) -- (0.199,-0.769) -- (0.297,-0.763) -- (0.395,-0.756) -- (0.492,-0.746) -- (0.587,-0.735) -- (0.681,-0.721) -- (0.773,-0.706) -- (0.863,-0.689) -- (0.950,-0.669) -- (1.035,-0.648) -- (1.117,-0.625) -- (1.196,-0.601) -- (1.271,-0.574) -- (1.344,-0.546);
  \draw[figblue, line width=1.15pt] (-1.267,0.064) -- (-1.181,0.031) -- (-1.090,0.001) -- (-0.995,-0.027) -- (-0.896,-0.052) -- (-0.792,-0.075) -- (-0.685,-0.094) -- (-0.576,-0.111) -- (-0.464,-0.125) -- (-0.349,-0.136) -- (-0.234,-0.143) -- (-0.117,-0.148) -- (0.000,-0.150) -- (0.117,-0.148) -- (0.234,-0.143) -- (0.349,-0.136) -- (0.464,-0.125) -- (0.576,-0.111) -- (0.685,-0.094) -- (0.792,-0.075) -- (0.896,-0.052) -- (0.995,-0.027) -- (1.090,0.001) -- (1.181,0.031) -- (1.267,0.064);
  \draw[line width=0.95pt] (0.000,-0.773) -- (0.000,-0.716) -- (0.000,-0.659) -- (0.000,-0.601) -- (0.000,-0.542) -- (0.000,-0.483) -- (0.000,-0.423) -- (0.000,-0.363) -- (0.000,-0.302) -- (0.000,-0.241) -- (0.000,-0.180) -- (0.000,-0.119) -- (0.000,-0.057) -- (0.000,0.004) -- (0.000,0.066) -- (0.000,0.127) -- (0.000,0.189) -- (0.000,0.250) -- (0.000,0.311) -- (0.000,0.371);
  \draw[->, line width=0.85pt] (0.000,-0.150) -- (0.000,0.324);
  \draw[->, figblue, line width=0.9pt] (0.000,-0.150) -- (0.532,-0.150);
  \fill (-1.344,-0.546) circle (1.3pt);
  \fill (1.344,-0.546) circle (1.3pt);
  \fill (0.000,1.736) circle (1.3pt);
  \fill[figteal] (0.000,-0.773) circle (1.45pt);
  \fill (0.000,-0.150) circle (1.4pt);
  \fill[figcoral] (0.000,0.371) circle (1.6pt);
  \node[below] at (0.000,-0.833) {$p \in F$};
  \node[left] at (-0.050,-0.130) {$x$};
  \node[left] at (-0.030,0.364) {$e_1$};
  \node[above, figblue] at (0.572,-0.130) {$e_2$};
  \node[right, figblue] at (1.347,0.094) {$\cos r$};
  \node[right, figcoral] at (0.100,0.471) {$\Cut(\mathcal{S})$};
  \node[below left, figteal] at (-0.964,-0.626) {$F$};
  \node[anchor=west] at (-2.60, -1.56) {\textbf{(b)} Cross-section of $V(t) = \frac{1}{2} d(t,\mathcal{S})^2$};
  \fill[figteal, fill opacity=0.12] (-2.250,-3.220) rectangle (2.250,-2.284);
  \draw[figteal, densely dotted, line width=0.75pt] (-2.250,-2.284) -- (2.250,-2.284);
  \draw[->, line width=0.65pt] (-2.370,-3.220) -- (2.500,-3.220) node[right] {$t$};
  \draw[->, line width=0.65pt] (-2.250,-3.300) -- (-2.250,-1.930) node[left] {$V$};
  \draw[line width=1.15pt] (-2.250,-3.220) -- (-2.156,-3.218) -- (-2.062,-3.214) -- (-1.969,-3.205) -- (-1.875,-3.194) -- (-1.781,-3.179) -- (-1.688,-3.162) -- (-1.594,-3.140) -- (-1.500,-3.116) -- (-1.406,-3.088) -- (-1.312,-3.058) -- (-1.219,-3.023) -- (-1.125,-2.986) -- (-1.031,-2.945) -- (-0.938,-2.901) -- (-0.844,-2.854) -- (-0.750,-2.804) -- (-0.656,-2.750) -- (-0.562,-2.694) -- (-0.469,-2.633) -- (-0.375,-2.570) -- (-0.281,-2.503) -- (-0.188,-2.433) -- (-0.094,-2.360) -- (0.000,-2.284);
  \draw[line width=1.15pt] (0.000,-2.284) -- (0.094,-2.360) -- (0.188,-2.433) -- (0.281,-2.503) -- (0.375,-2.570) -- (0.469,-2.633) -- (0.562,-2.694) -- (0.656,-2.750) -- (0.750,-2.804) -- (0.844,-2.854) -- (0.938,-2.901) -- (1.031,-2.945) -- (1.125,-2.986) -- (1.219,-3.023) -- (1.312,-3.058) -- (1.406,-3.088) -- (1.500,-3.116) -- (1.594,-3.140) -- (1.688,-3.162) -- (1.781,-3.179) -- (1.875,-3.194) -- (1.969,-3.205) -- (2.062,-3.214) -- (2.156,-3.218) -- (2.250,-3.220);
  \draw[figcoral, densely dashed, line width=0.75pt] (0,-3.220) -- (0,-2.284);
  \fill[figcoral] (0,-2.284) circle (1.7pt);
  \node[above, figcoral] at (0.04,-2.254) {concave kink};
  \node[below] at (-2.250,-3.250) {$0$};
  \node[below, figcoral] at (0,-3.250) {$R$};
  \node[below] at (2.250,-3.250) {$2R$};
  \node[anchor=east, figteal] at (2.210,-2.454) {$\frac{1}{2}R_{\max}^2$};
\end{tikzpicture}
}

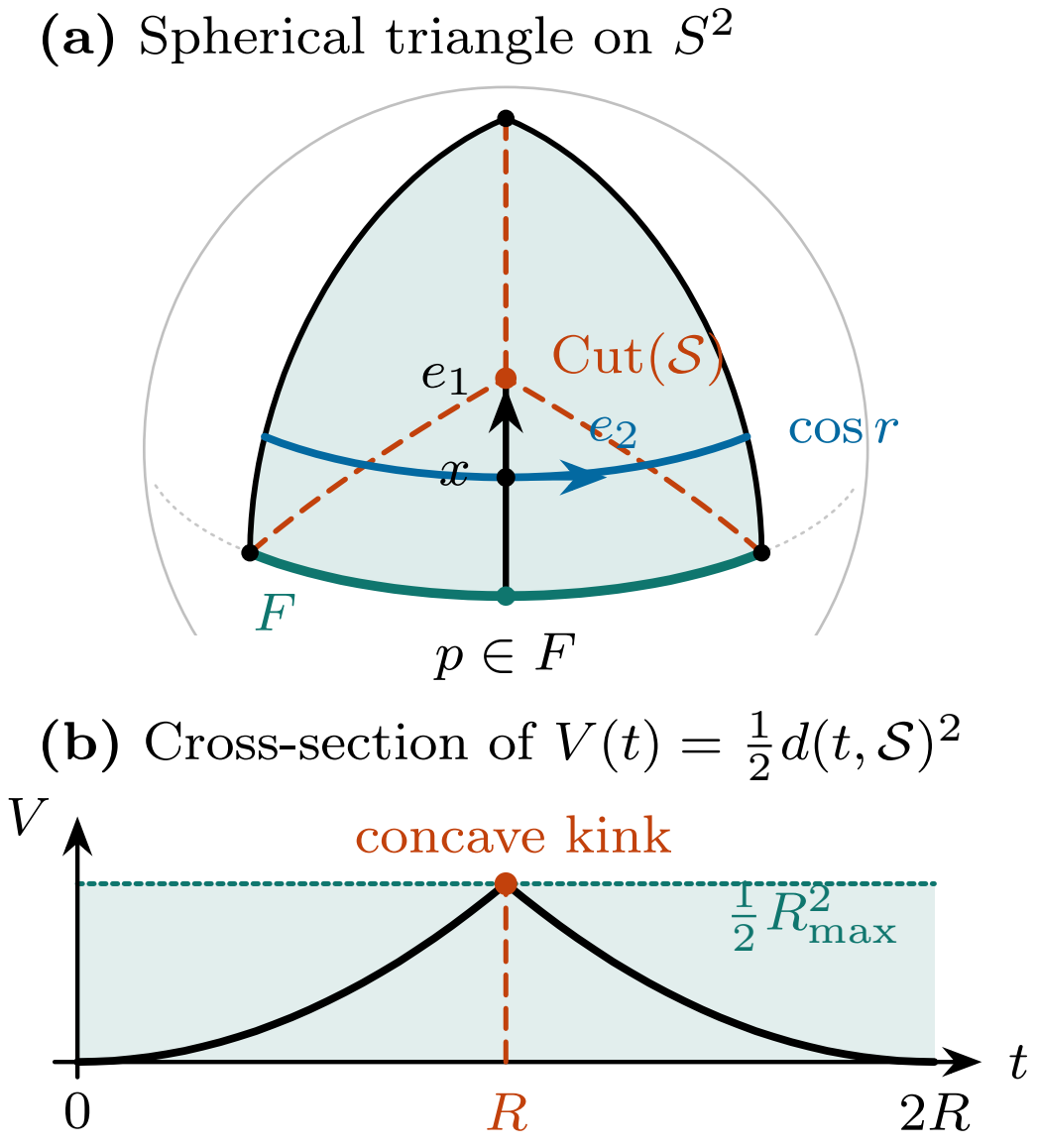
\captionof{figure}{Geometry of $V(x) = \frac{1}{2}d(x,\mathcal{S})^2$ on~$S^2$. \textbf{(a)}~Equidistant curves to a great-circle edge~$F$ shrink by $\cos r$, yielding longitudinal eigenvalue $-r\tan r$ while geodesics meet at $\Cut(\mathcal{S})$. \textbf{(b)}~Cross-section showing the concave kink at $t = R$ inside the bounded strip $0 \le V \le \frac{1}{2}R_{\max}^2$.}
\label{fig:equidistant-kink}
\end{minipage}
\medskip

\subsection{Global continuous LSI, hypercontractivity, and Talagrand's inequality}
\label{subsec:global-lsi}

Despite the concave ridge kink in \cref{rem:cut-locus-kink}, viewing $d\nu$ as a bounded perturbation of the uniform measure on the round sphere~$S^{N-1}$ yields rigorous global functional inequalities without requiring $C^2$ regularity of~$V$.

\begin{theorem}[Global continuous $\LSI$, hypercontractivity, and Talagrand's inequality]
\label{thm:global-lsi}
Let $N \ge 3$, let $P \subset \R^N$ be a finite convex $N$-polytope enclosing the origin, and let $\mathcal{S} \subset S^{N-1}$ be the radial projection of its $1$-skeleton~$G$ (or any $k$-skeleton). Set $R_{\max} := \max_{x \in S^{N-1}} d(x, \mathcal{S}) < \pi/2$, and let $d\nu := Z^{-1} e^{-V(x)}\,d\Vol$ with $V(x) := \frac{1}{2} d(x, \mathcal{S})^2$. Define
\begin{equation}
\label{eq:hs-constant}
    \tilde{\rho} := (N - 2)\,e^{-R_{\max}^2/2} > 0.
\end{equation}
Then:
\begin{enumerate}[label=(\textit{\roman*})]
    \item The probability measure~$d\nu$ satisfies the global continuous logarithmic Sobolev inequality $\LSI(\tilde{\rho})$ on~$S^{N-1}$, namely $\Ent_\nu(f^2) \le \frac{2}{\tilde{\rho}} \int_{S^{N-1}} \|\nabla f\|^2\,d\nu$.
    \item The diffusion semigroup associated with the Dirichlet form $\int_{S^{N-1}} \|\nabla f\|^2\,d\nu$ is hypercontractive.
    \item The measure~$d\nu$ satisfies Talagrand's quadratic transportation-entropy inequality $T(\tilde{\rho})$, namely
    \begin{equation*}
        W_2(\mu, \nu) \le \sqrt{\frac{2\,H(\mu \mid \nu)}{\tilde{\rho}}}
    \end{equation*}
    for every probability measure~$\mu$ on~$S^{N-1}$ absolutely continuous with respect to~$\nu$.
\end{enumerate}
\end{theorem}

\begin{proof}
Let $\nu_0 := \Vol(S^{N-1})^{-1}\,d\Vol$ be the normalized uniform probability measure on~$S^{N-1}$, written as $d\nu_0 = e^{-\Psi}\,d\Vol$ with the constant smooth potential $\Psi := \log\Vol(S^{N-1}) \in C^2(S^{N-1})$. Since $N \ge 3$, we have $\nabla^2\Psi + \Ric = (N - 2)g$ globally on~$S^{N-1}$ with $N - 2 > 0$.
By the Bakry--\'Emery theorem~\cite{BakryEmery:85} (see also Otto and Villani~\cite[Theorem~2]{OttoVillani:00}), $\nu_0$ satisfies $\LSI(N - 2)$.

Now write $d\nu = e^{-\psi}\,d\nu_0$, where $\psi(x) := V(x) + \log(Z / \Vol(S^{N-1}))$. Because $0 \le V(x) \le \frac{1}{2} R_{\max}^2$ everywhere on~$S^{N-1}$, we have $\psi \in L^\infty(S^{N-1})$ with oscillation
\begin{equation*}
    \osc(\psi) = \sup_{S^{N-1}} V - \inf_{S^{N-1}} V = \frac{1}{2} R_{\max}^2.
\end{equation*}
Applying the Holley--Stroock perturbation lemma~\cite{HolleyStroock:87} (see Otto and Villani~\cite[p.~366]{OttoVillani:00}) yields $\LSI(\tilde{\rho})$ for~$d\nu$ with $\tilde{\rho} = (N - 2)e^{-\osc(\psi)} = (N - 2)e^{-R_{\max}^2/2}$, proving~(\textit{i}). Part~(\textit{ii}) follows immediately from Gross's equivalence between $\LSI$ and hypercontractivity~\cite{Gross:75}.
Finally, applying Otto and Villani's bounded-perturbation corollary~\cite[Corollary~2.2]{OttoVillani:00} to $d\nu = e^{-\Psi - \psi}\,d\Vol$ (justified by uniform smooth approximation of $\psi \in L^\infty(S^{N-1})$ in Theorem~1 of Otto and Villani~\cite{OttoVillani:00}, whose lower curvature constant~$C$ does not enter the bound) establishes~$T(\tilde{\rho})$, proving~(\textit{iii}).
\end{proof}

Notice that the global constant~$\tilde{\rho}$ in~\eqref{eq:hs-constant} is strictly decreasing in $R_{\max}$.
Thus minimizing $R_{\max}$ both improves the global $\LSI$ and Talagrand constants (toward the round-sphere value $N - 2$) and controls the pointwise Bakry--\'Emery positivity condition~\eqref{eq:be-constraint} on $S^{N-1} \setminus \Cut(\mathcal{S})$.

\subsection{Regular Platonic graphs on \texorpdfstring{$S^2$}{S2}}
\label{subsec:platonic-s2}

When $N = 3$, the $1$-skeleton~$G$ of a $3$-polytope radially projected onto~$S^2$ coincides with the $(N - 2)$-skeleton of facet boundaries, so $R_{\max}(G)$ is the maximal spherical face inradius.
Condition~\eqref{eq:be-constraint} simplifies to $R_{\max} \tan R_{\max} < 1$, whose unique root on $[0, \pi/2)$ is
\begin{equation*}
    R_{\mathrm{crit}} \approx 0.8603\text{ radians } (49.29^\circ).
\end{equation*}
Any face with spherical inradius exceeding $R_{\mathrm{crit}}$ breaks pointwise positivity of~$\Ric_V$ on $S^2 \setminus \Cut(G)$.

\begin{example}[Regular tetrahedron on~$S^2$]
\label{ex:tetrahedron}
The $1$-skeleton of a regular tetrahedron ($3$-simplex) inscribed in~$S^2$ partitions the sphere into four equilateral spherical triangles of area~$\pi$.
By Girard's theorem, the interior angle~$A$ at each vertex satisfies $3A - \pi = \pi$, so $A = 2\pi/3 = 120^\circ$.
Consider the minimizing geodesic segment from the face center to an edge midpoint, whose length is the face inradius~$R$, called the \emph{apothem}.
Drawing the apothem forms a right spherical triangle with angles $\pi/2$ (at the midpoint), $\pi/3$ (at the face center), and $A/2 = \pi/3$ (at the vertex). By Napier's rules,
\begin{equation*}
    \cos\left(\frac{A}{2}\right) = \sin\left(\frac{\pi}{3}\right)\cos R \implies \frac{1}{2} = \frac{\sqrt{3}}{2}\cos R \implies \cos R = \frac{1}{\sqrt{3}}.
\end{equation*}
Thus $R = \arccos(1/\sqrt{3}) \approx 0.9553$ radians and
\begin{equation*}
    R \tan R = \arccos\left(\frac{1}{\sqrt{3}}\right)\sqrt{2} \approx 1.3510 > 1.
\end{equation*}
Hence the regular tetrahedron fails the pointwise condition~\eqref{eq:be-constraint} on $S^2 \setminus \Cut(G)$, even though \cref{thm:global-lsi} still provides a global $\LSI$ with $\tilde{\rho} = e^{-R^2/2} \approx 0.6336$.
\end{example}

\begin{lemma}[Inradius of the regular icosahedral face]
\label{lem:icosahedron-inradius}
Let $G \subset S^2$ be the radial projection of the $1$-skeleton of the regular icosahedron.
Then the maximal distance $R_{\max}$ from a face center to~$G$ is
\begin{equation}
\label{eq:icosahedron-inradius}
    R_{\max} = \arcsin\bigl(\sin(36^\circ)\sin(R_{\mathrm{face}})\bigr) = \arcsin\left(\frac{1}{\phi\sqrt{3}}\right) \approx 0.3649\text{ radians},
\end{equation}
where $\phi := (1 + \sqrt{5})/2$ is the golden ratio and $R_{\mathrm{face}}$ is the spherical circumradius of a triangular face.
\end{lemma}

\begin{proof}
Each of the $20$ faces is an equilateral spherical triangle with interior angle $A = 2\pi/5 = 72^\circ$. By the spherical law of cosines for angles, the edge length~$c$ satisfies $\cos c = \cos A / (1 - \cos A) = 1/\sqrt{5}$.
In the right spherical triangle formed by the face center, a vertex, and an edge midpoint, the angle at the vertex is $A/2 = 36^\circ$, the hypotenuse is $R_{\mathrm{face}}$, and the leg adjacent to the vertex is $c/2$. Hence
\begin{equation*}
    \tan R_{\mathrm{face}} = \frac{\tan(c/2)}{\cos(36^\circ)} = 3 - \sqrt{5}.
\end{equation*}
Applying the spherical law of sines to the same right triangle (whose angle at the edge midpoint is $90^\circ$) gives
\begin{equation*}
    \sin R_{\max} = \sin(36^\circ)\sin(R_{\mathrm{face}}) = \frac{1}{\phi\sqrt{3}}.
\end{equation*}
Taking the arcsine yields $R_{\max} \approx 0.3649$ radians ($20.91^\circ$).
\end{proof}

\Cref{lem:icosahedron-inradius} yields $R_{\max} \tan R_{\max} \approx 0.3649 \times 0.3820 \approx 0.1394 < 1$ for the regular icosahedron.
These values give the regular-locus curvature bound $\rho = 1 - R_{\max} \tan R_{\max} \approx 0.8606 > 0$ and the global Holley--Stroock constant $\tilde{\rho} = e^{-R_{\max}^2/2} \approx 0.9356$.
Applying the general spherical trigonometry identity $\cos(A/2) = \sin(\pi/n)\cos R$ (for a regular spherical $n$-gon face of interior angle~$A$) to all five Platonic solids yields Table~\ref{tab:platonic} (see also \cref{fig:threshold-curves}(a)).

\begin{table}[htbp]
\centering
\caption{Face inradii, pointwise Bakry--\'Emery thresholds, and global $\LSI$ constants for the five Platonic graphs on~$S^2$.}
\label{tab:platonic}
\footnotesize
\setlength{\tabcolsep}{4pt}
\begin{tabular}{@{}lcccccc@{}}
\toprule
\textbf{Polytope} & \textbf{Faces ($F$)} & \textbf{Sides ($n$)} & \textbf{Inradius $R$} & $R \tan R$ & \textbf{$R \tan R < 1$} & \textbf{Global $\tilde{\rho}$} \\
\midrule
Tetrahedron & $4$ & $3$ & $0.9553$ & $1.351$ & Fails & $0.634$ \\
Cube & $6$ & $4$ & $0.7854$ & $0.785$ & Passes & $0.735$ \\
Octahedron & $8$ & $3$ & $0.6155$ & $0.435$ & Passes & $0.827$ \\
Dodecahedron & $12$ & $5$ & $0.5536$ & $0.342$ & Passes & $0.858$ \\
Icosahedron & $20$ & $3$ & $0.3649$ & $0.139$ & Passes & $0.936$ \\
\bottomrule
\end{tabular}
\end{table}

\section{Uniformization, higher-dimensional simplices, and adversarial embeddings}
\label{sec:simplices-adversarial}

In Section~\ref{sec:hessian} we proved that on~$S^2$ ($N = 3$) the regular tetrahedron fails the pointwise Bakry--\'Emery condition~\eqref{eq:be-constraint}.
This example motivates three questions: how embedding uniformity controls $R_{\max}$, how regular $N$-simplices behave in dimensions $N \ge 4$ for both their $(N - 2)$-skeleton and their $1$-skeleton, and whether degenerate linear embeddings fail~\eqref{eq:be-constraint} in every dimension.

\subsection{Uniformization and the min-max inradius problem}
\label{subsec:uniformization-minmax}

Let $\mathcal{F}$ be the set of facets of a radially projected convex $N$-polytope on~$S^{N-1}$, and let $R_f$ denote the spherical inradius of a facet $f \in \mathcal{F}$ (the distance from the facet center to its ridge boundary).
Because $R \mapsto R \tan R$ is strictly increasing on $[0, \pi/2)$ and $\tilde{\rho} = (N - 2)e^{-R_{\max}^2/2}$ is strictly decreasing in~$R_{\max}$, optimizing both the pointwise Bakry--\'Emery bound and the global $\LSI$ constant corresponds to minimizing the maximal distance to the skeleton.
When $\mathcal{S} = \mathcal{S}_{N-2}$ is the facet-ridge skeleton, this optimization reduces to the min-max problem
\begin{equation*}
    \min_{\text{embeddings}} \max_{f \in \mathcal{F}} R_f.
\end{equation*}

Because the total volume $\Vol(S^{N-1})$ is fixed and partitioned among the $F := |\mathcal{F}|$ facets, an irregular embedding with wide variance in edge lengths forces at least one facet to have inradius well above the average, risking $R_f \tan R_f \ge N - 2$.
Uniformizing the vertex distribution lowers the maximal inradius, though \cref{ex:tetrahedron} shows that on~$S^2$ uniformization cannot overcome too few faces ($F = 4$).

\subsection{Regular \texorpdfstring{$N$}{N}-simplices on \texorpdfstring{$S^{N-1}$}{S(N-1)}: ridges versus the \texorpdfstring{$1$}{1}-skeleton}
\label{subsec:higher-simplices}

In dimensions $N \ge 4$, the boundary of a facet of an $N$-polytope is formed by $(N - 2)$-dimensional ridges rather than $1$-dimensional edges.
On the regular $N$-simplex inscribed in~$S^{N-1}$, this geometric distinction produces opposite outcomes for~$\mathcal{S}_{N-2}$ and~$G$ (\cref{fig:threshold-curves}(b)).

\medskip
\noindent\begin{minipage}[t]{0.49\textwidth}
\setlength{\parindent}{12pt}
\begin{proposition}[Regular $N$-simplices on~$S^{N-1}$]
\label{prop:simplex-dim}
Let $P_N \subset \R^N$ ($N \ge 3$) be the regular $N$-simplex inscribed in~$S^{N-1}$, with $N + 1$ vertices, $1$-skeleton~$G$, and $(N - 2)$-skeleton~$\mathcal{S}_{N-2}$.
\begin{enumerate}[label=(\textit{\roman*})]
    \item \emph{Facet-ridge skeleton.} Let $R_{\mathrm{ridge}}(N) := \max_{x \in S^{N-1}} d(x, \mathcal{S}_{N-2})$. Then
    \begin{align*}
        \cos R_{\mathrm{ridge}}(N) &= \sqrt{\frac{N - 1}{2N}}, \\
        \tan R_{\mathrm{ridge}}(N) &= \sqrt{\frac{N + 1}{N - 1}}.
    \end{align*}
    In particular, $R_{\mathrm{ridge}}(N) \tan R_{\mathrm{ridge}}(N)$ decreases strictly toward~$\pi/4$, fails~\eqref{eq:be-constraint} at $N = 3$, and satisfies $R_{\mathrm{ridge}}(N) \tan R_{\mathrm{ridge}}(N) < N - 2$ for every $N \ge 4$.
    \item \emph{$1$-skeleton.} The distance from a facet center to~$G$ satisfies
    \begin{align*}
        R_{\mathrm{edge}}(N) &:= \arccos\sqrt{\frac{2}{N(N - 1)}}, \\
        \tan R_{\mathrm{edge}}(N) &= \sqrt{\frac{N(N - 1) - 2}{2}},
    \end{align*}
    giving $R_{\mathrm{edge}}(N) \tan R_{\mathrm{edge}}(N) > N - 2$ for all $N \ge 3$. Thus the $1$-skeleton fails~\eqref{eq:be-constraint} in every dimension $N \ge 3$.
\end{enumerate}
\end{proposition}
\end{minipage}\hfill%
\begin{minipage}[t]{0.48\textwidth}
\vspace{0pt}\centering
\resizebox{\linewidth}{!}{%
\begin{tikzpicture}[>=Stealth, font=\scriptsize, line cap=round, line join=round]
  \node[anchor=west] at (-0.55, 2.95) {\textbf{(a)} Platonic graphs on $S^2$ ($N = 3$)};
  \fill[figteal, fill opacity=0.10] (0.000,0.000) rectangle (5.100,1.515);
  \fill[figcoral, fill opacity=0.09] (0.000,1.515) rectangle (5.100,2.500);
  \draw[->, line width=0.65pt] (0.000,0.000) -- (5.300,0.000) node[below] {$R$};
  \draw[->, line width=0.65pt] (0.000,0.000) -- (0.000,2.660);
  \node[anchor=east, font=\tiny] at (-0.060,2.560) {$R\tan R$};
  \draw (1.889,0.000) -- (1.889,-0.070) node[below] {$0.4$};
  \draw (4.722,0.000) -- (4.722,-0.070) node[below] {$1.0$};
  \draw (0.000,0.758) -- (-0.070,0.758) node[left] {$0.5$};
  \draw (0.000,1.515) -- (-0.070,1.515) node[left] {$1.0$};
  \draw (0.000,2.273) -- (-0.070,2.273) node[left] {$1.5$};
  \draw[densely dashed, line width=0.75pt] (0.000,1.515) -- (5.100,1.515);
  \draw[densely dotted, line width=0.75pt] (4.063,0.000) -- (4.063,1.515);
  \node[below, font=\tiny] at (4.023,-0.050) {$R_{\mathrm{crit}}$};
  \draw[line width=1.1pt] (0.000,0.000) -- (0.109,0.001) -- (0.218,0.003) -- (0.327,0.007) -- (0.436,0.013) -- (0.545,0.020) -- (0.654,0.029) -- (0.763,0.040) -- (0.871,0.052) -- (0.980,0.066) -- (1.089,0.082) -- (1.198,0.100) -- (1.307,0.119) -- (1.416,0.140) -- (1.525,0.164) -- (1.634,0.189) -- (1.743,0.216) -- (1.852,0.246) -- (1.961,0.277) -- (2.070,0.311) -- (2.179,0.348) -- (2.288,0.386) -- (2.397,0.428) -- (2.505,0.472) -- (2.614,0.519) -- (2.723,0.568) -- (2.832,0.621) -- (2.941,0.678) -- (3.050,0.738) -- (3.159,0.801) -- (3.268,0.869) -- (3.377,0.941) -- (3.486,1.018) -- (3.595,1.099) -- (3.704,1.186) -- (3.813,1.278) -- (3.922,1.377) -- (4.031,1.483) -- (4.139,1.596) -- (4.248,1.717) -- (4.357,1.846) -- (4.466,1.986) -- (4.575,2.137) -- (4.684,2.300) -- (4.793,2.476);
  \fill[figteal] (1.723,0.211) circle (1.85pt);
  \node[above left, figteal, font=\tiny] at (1.703,0.251) {Icos};
  \fill[figteal] (2.614,0.518) circle (1.85pt);
  \node[above left, figteal, font=\tiny] at (2.594,0.558) {Dodec};
  \fill[figteal] (2.906,0.659) circle (1.85pt);
  \node[below right, figteal, font=\tiny] at (2.936,0.639) {Oct};
  \fill[figteal] (3.709,1.190) circle (1.85pt);
  \node[above left, figteal, font=\tiny] at (3.669,1.210) {Cube};
  \fill[figcoral] (4.511,2.047) circle (1.85pt);
  \node[left, figcoral, font=\tiny] at (4.461,2.067) {Tet};
  \node[anchor=west, figteal, font=\tiny] at (0.14, 1.30) {passes ($\Ric_V > 0$)};
  \node[anchor=west, figcoral, font=\tiny] at (0.14, 2.24) {fails ($R\tan R \ge 1$)};
  \node[anchor=west] at (-0.55, -0.75) {\textbf{(b)} Regular $N$-simplex: ridges vs.\ $1$-skeleton};
  \draw[->, line width=0.65pt] (0.000,-3.950) -- (5.300,-3.950) node[below] {$N$};
  \draw[->, line width=0.65pt] (0.000,-3.950) -- (0.000,-1.040);
  \node[anchor=east, font=\tiny] at (-0.060,-1.140) {$R\tan R$};
  \draw (0.352,-3.950) -- (0.352,-4.020) node[below] {$3$};
  \draw (1.231,-3.950) -- (1.231,-4.020) node[below] {$4$};
  \draw (2.110,-3.950) -- (2.110,-4.020) node[below] {$5$};
  \draw (2.990,-3.950) -- (2.990,-4.020) node[below] {$6$};
  \draw (3.869,-3.950) -- (3.869,-4.020) node[below] {$7$};
  \draw (4.748,-3.950) -- (4.748,-4.020) node[below] {$8$};
  \draw (0.000,-3.226) -- (-0.070,-3.226) node[left] {$2$};
  \draw (0.000,-2.503) -- (-0.070,-2.503) node[left] {$4$};
  \draw (0.000,-1.779) -- (-0.070,-1.779) node[left] {$6$};
  \fill[figteal, fill opacity=0.09] (0.352,-3.950) -- (0.352,-3.588) -- (1.231,-3.226) -- (2.110,-2.864) -- (2.990,-2.503) -- (3.869,-2.141) -- (4.748,-1.779) -- (4.748,-3.950) -- cycle;
  \draw[figteal, densely dotted, line width=0.65pt] (0.000,-3.666) -- (5.100,-3.666);
  \node[right, figteal, font=\tiny] at (5.120,-3.666) {$\frac{\pi}{4}$};
  \draw[densely dashed, line width=0.85pt] (0.352,-3.588) -- (1.231,-3.226) -- (2.110,-2.864) -- (2.990,-2.503) -- (3.869,-2.141) -- (4.748,-1.779);
  \draw[figcoral, line width=1.15pt] (0.352,-3.461) -- (1.231,-3.019) -- (2.110,-2.594) -- (2.990,-2.177) -- (3.869,-1.764) -- (4.748,-1.354);
  \draw[figteal, line width=1.15pt] (0.352,-3.461) -- (1.231,-3.524) -- (2.110,-3.557) -- (2.990,-3.578) -- (3.869,-3.592) -- (4.748,-3.602);
  \fill[figcoral] (0.352,-3.461) circle (1.65pt);
  \fill[figcoral] (1.231,-3.019) circle (1.65pt);
  \fill[figcoral] (2.110,-2.594) circle (1.65pt);
  \fill[figcoral] (2.990,-2.177) circle (1.65pt);
  \fill[figcoral] (3.869,-1.764) circle (1.65pt);
  \fill[figcoral] (4.748,-1.354) circle (1.65pt);
  \fill[figteal] (0.352,-3.461) circle (1.65pt);
  \fill[figteal] (1.231,-3.524) circle (1.65pt);
  \fill[figteal] (2.110,-3.557) circle (1.65pt);
  \fill[figteal] (2.990,-3.578) circle (1.65pt);
  \fill[figteal] (3.869,-3.592) circle (1.65pt);
  \fill[figteal] (4.748,-3.602) circle (1.65pt);
  \node[above left, figcoral, font=\tiny] at (2.940,-2.087) {$1$-skeleton $G$};
  \node[below right, font=\tiny] at (3.040,-2.743) {threshold $N-2$};
  \node[above, figteal, font=\tiny] at (3.419,-3.522) {$(N-2)$-skeleton $\mathcal{S}_{N-2}$};
\end{tikzpicture}
}

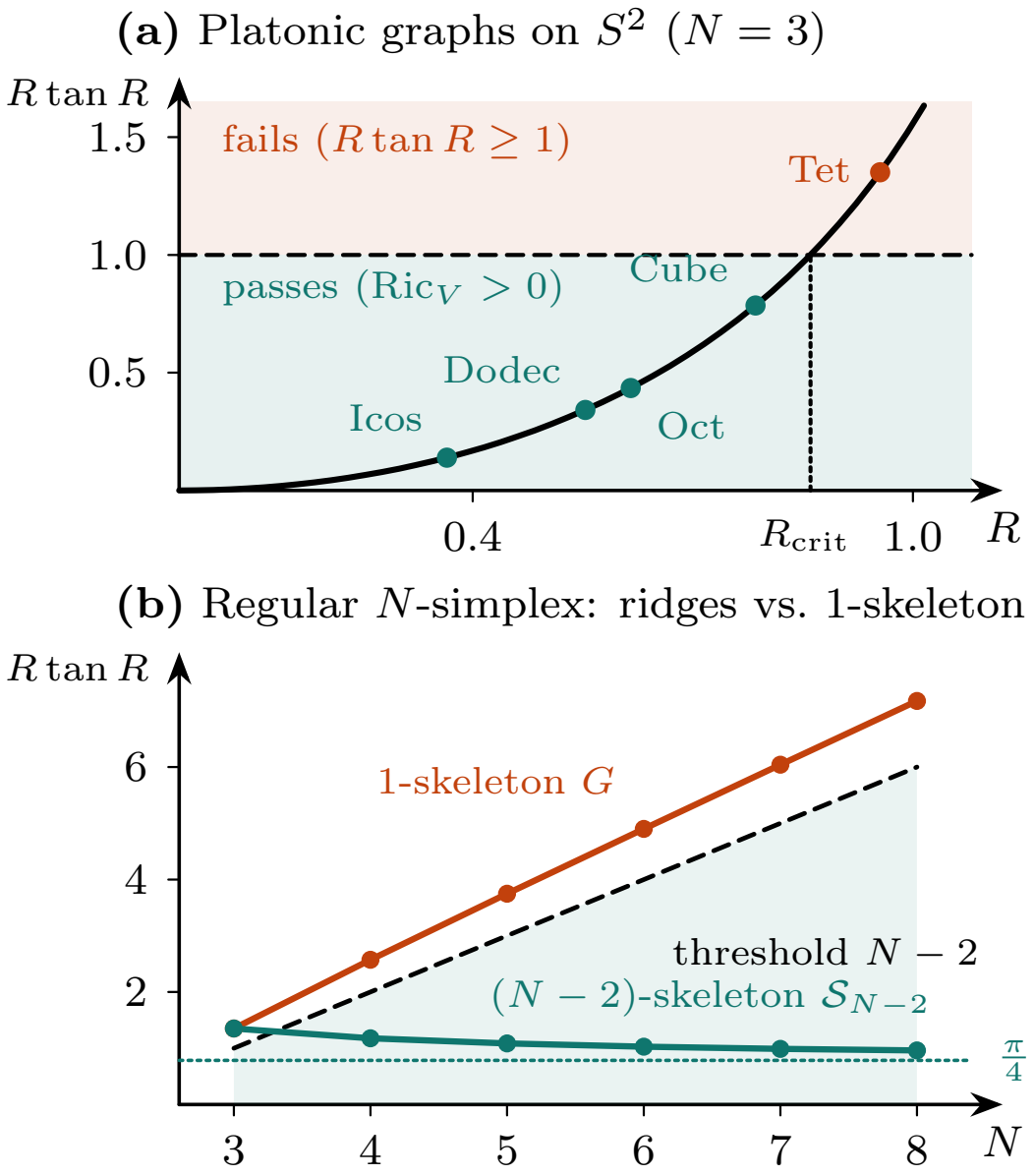
\captionof{figure}{Pointwise curvature threshold $R\tan R < N - 2$. \textbf{(a)}~The five Platonic graphs on~$S^2$ relative to $R_{\mathrm{crit}} \approx 0.8603$. \textbf{(b)}~Regular $N$-simplex across dimensions: $\mathcal{S}_{N-2}$ passes for every $N \ge 4$, while $G$ fails in every dimension.}
\label{fig:threshold-curves}
\end{minipage}
\medskip

\begin{proof}
Let $v_1, \dots, v_{N+1} \in S^{N-1} \subset \R^N$ be the $N + 1$ vertices of the regular $N$-simplex, so that $\langle v_i, v_j \rangle = -1/N$ for all $i \neq j$.
The facet opposite~$v_{N+1}$ has intrinsic center $c := -v_{N+1}$. Fix $m \in \{1, \dots, N - 1\}$, and consider the normalized midpoint $M_m$ of the $(m - 1)$-face spanned by $v_1, \dots, v_m$. Because
\begin{equation*}
    \left\|\sum_{i=1}^m v_i\right\|^2 = m - \frac{m(m - 1)}{N} = \frac{m(N - m + 1)}{N},
\end{equation*}
we obtain $M_m = \sqrt{N / (m(N - m + 1))}\,\sum_{i=1}^m v_i$ and
\begin{equation}
\label{eq:simplex-face-dist}
    \langle c, M_m \rangle = \sqrt{\frac{N}{m(N - m + 1)}} \cdot \frac{m}{N} = \sqrt{\frac{m}{N(N - m + 1)}}.
\end{equation}

In~(\textit{i}), a ridge of the facet opposite~$v_{N+1}$ is spanned by $m = N - 1$ vertices. Substituting $m = N - 1$ into~\eqref{eq:simplex-face-dist} gives $\cos R_{\mathrm{ridge}}(N) = \sqrt{(N - 1)/(2N)}$ and $\tan R_{\mathrm{ridge}}(N) = \sqrt{(N + 1)/(N - 1)}$.
As $R_{\mathrm{ridge}}(N)$ and $\tan R_{\mathrm{ridge}}(N)$ both decrease strictly with~$N$, the product $f(N) := R_{\mathrm{ridge}}(N) \tan R_{\mathrm{ridge}}(N)$ decreases strictly with limit $(\pi/4) \cdot 1 = \pi/4 \approx 0.7854$. Direct evaluation yields:
\begin{enumerate}
    \item $N = 3$ (tetrahedron on~$S^2$): $R_{\mathrm{ridge}}(3) \tan R_{\mathrm{ridge}}(3) \approx 0.9553 \times 1.4142 \approx 1.351 > 1$ (fails).
    \item $N = 4$ ($5$-cell on~$S^3$): $R_{\mathrm{ridge}}(4) \tan R_{\mathrm{ridge}}(4) \approx 0.9117 \times 1.2910 \approx 1.177 < 2$ (passes).
    \item $N = 5$ ($5$-simplex on~$S^4$): $R_{\mathrm{ridge}}(5) \tan R_{\mathrm{ridge}}(5) \approx 0.8861 \times 1.2247 \approx 1.085 < 3$ (passes).
\end{enumerate}
Since $f(N) \le f(4) < 2 \le N - 2$ for all $N \ge 4$, part~(\textit{i}) follows.

In~(\textit{ii}), an edge of the facet opposite~$v_{N+1}$ has $m = 2$ vertices.
By~\eqref{eq:simplex-face-dist}, the distance from~$c$ to its midpoint~$M_2$ is $R_{\mathrm{edge}}(N) = \arccos\sqrt{2/(N(N - 1))}$, while every point on an edge incident to~$v_{N+1}$ has inner product with~$c = -v_{N+1}$ at most $1/N < \sqrt{2/(N(N - 1))}$. Thus $d(c, G) = R_{\mathrm{edge}}(N) \le R_{\max}(G)$ and
\begin{equation*}
    \tan R_{\mathrm{edge}}(N) = \sqrt{\frac{N(N - 1) - 2}{2}} = \sqrt{\frac{(N - 2)(N + 1)}{2}}.
\end{equation*}
Direct calculation for $N = 3, 4, 5, 6$ gives $R_{\mathrm{edge}}(N)\tan R_{\mathrm{edge}}(N) \approx 1.351 > 1$, $2.572 > 2$, $3.747 > 3$, and $4.900 > 4$, respectively. When $N \ge 7$, set $u := \sqrt{2/(N(N - 1))} < \sqrt{2}/(N - 1)$. Because $\arccos$ is strictly concave on $[0, 1]$, we have $\arccos(u) > \frac{\pi}{2}(1 - u)$. Moreover, $(N - 2)(N + 1) = (N - 1)^2 + (N - 3) > (N - 1)^2$. Multiplying these inequalities yields
\begin{equation*}
    R_{\mathrm{edge}}(N) \tan R_{\mathrm{edge}}(N) > \frac{\pi}{2\sqrt{2}}\bigl(N - 1 - \sqrt{2}\bigr) > N - 2
\end{equation*}
for all $N \ge 7$, because $\frac{\pi}{2\sqrt{2}} > 1.11$ and $1.11(N - 1 - \sqrt{2}) - (N - 2) = 0.11(N - 2) + 1.11(1 - \sqrt{2}) > 0.55 - 0.46 = 0.09 > 0$. Hence $R_{\max}(G) \tan R_{\max}(G) \ge R_{\mathrm{edge}}(N) \tan R_{\mathrm{edge}}(N) > N - 2$ for every $N \ge 3$.
\end{proof}

\subsection{Adversarial linear embeddings}
\label{subsec:adversarial}

Every facet of a radially projected convex $N$-polytope enclosing the origin lies in an open hemisphere of~$S^{N-1}$, so we have $R_{\max} < \pi/2$ and $L_{\max} - L_{\min} \le \pi$.
Nevertheless, linear deformations can drive $L_{\max}/L_{\min} \to \infty$ and push the maximal facet inradius arbitrarily close to~$\pi/2$, breaking~\eqref{eq:be-constraint} in every dimension (\cref{fig:adversarial-stretch}).

\medskip
\noindent\begin{minipage}[t]{0.49\textwidth}
\setlength{\parindent}{12pt}
\begin{proposition}[Adversarial linear sequence]
\label{prop:adversarial}
Let $N \ge 3$, and let $P \subset \R^N$ be any finite convex $N$-polytope enclosing the origin.
There exists a sequence of combinatorially isomorphic convex $N$-polytopes $P_k \subset \R^N$ enclosing the origin whose radially projected $1$-skeleta $G_k \subset S^{N-1}$ satisfy
\begin{align*}
    \lim_{k \to \infty} \frac{L_{\max}(G_k)}{L_{\min}(G_k)} &= \infty, \\
    \lim_{k \to \infty} R_{\max}(\mathcal{S}_{N-2}^{(k)}) &= \lim_{k \to \infty} R_{\max}(G_k) = \frac{\pi}{2},
\end{align*}
with $R_{\max}(\mathcal{S}_{N-2}^{(k)}) \le R_{\max}(G_k) < \pi/2$ for every~$k$.
In particular, both $G_k$ and $\mathcal{S}_{N-2}^{(k)}$ fail~\eqref{eq:be-constraint} for all sufficiently large~$k$.
\end{proposition}
\end{minipage}\hfill%
\begin{minipage}[t]{0.48\textwidth}
\vspace{0pt}\centering
\resizebox{\linewidth}{!}{%
\begin{tikzpicture}[>=Stealth, font=\scriptsize, line cap=round, line join=round]
  \draw[draw opacity=0.35, thin] (-1.860,0.000) circle (1.400);
  \draw[draw opacity=0.18, densely dotted] (-0.474,-0.085) -- (-0.460,-0.005) -- (-0.460,-0.000);
  \draw[draw opacity=0.18, densely dotted] (-3.260,0.000) -- (-3.250,-0.075) -- (-3.215,-0.154) -- (-3.158,-0.230) -- (-3.078,-0.302) -- (-2.978,-0.369) -- (-2.859,-0.430) -- (-2.722,-0.484) -- (-2.571,-0.529) -- (-2.407,-0.565) -- (-2.234,-0.591) -- (-2.055,-0.608) -- (-1.872,-0.614) -- (-1.689,-0.609) -- (-1.509,-0.594) -- (-1.336,-0.569) -- (-1.171,-0.534) -- (-1.017,-0.490) -- (-0.879,-0.438) -- (-0.757,-0.378) -- (-0.654,-0.311) -- (-0.571,-0.240) -- (-0.511,-0.164) -- (-0.474,-0.085);
  \fill[figcoral, fill opacity=0.18] (-2.449,0.297) -- (-2.337,0.330) -- (-2.221,0.361) -- (-2.103,0.389) -- (-1.983,0.414) -- (-1.862,0.435) -- (-1.741,0.454) -- (-1.621,0.469) -- (-1.502,0.480) -- (-1.387,0.487) -- (-1.275,0.491) -- (-1.167,0.491) -- (-1.065,0.487) -- (-0.969,0.480) -- (-0.880,0.468) -- (-0.860,0.560) -- (-0.847,0.647) -- (-0.842,0.729) -- (-0.844,0.805) -- (-0.855,0.875) -- (-0.873,0.939) -- (-0.899,0.995) -- (-0.933,1.043) -- (-0.974,1.084) -- (-1.021,1.116) -- (-1.075,1.139) -- (-1.135,1.154) -- (-1.201,1.159) -- (-1.271,1.156) -- (-1.383,1.207) -- (-1.499,1.249) -- (-1.617,1.282) -- (-1.737,1.304) -- (-1.858,1.317) -- (-1.979,1.319) -- (-2.099,1.311) -- (-2.218,1.293) -- (-2.333,1.265) -- (-2.445,1.227) -- (-2.553,1.179) -- (-2.655,1.123) -- (-2.751,1.058) -- (-2.840,0.985) -- (-2.860,0.978) -- (-2.873,0.964) -- (-2.878,0.942) -- (-2.876,0.913) -- (-2.865,0.877) -- (-2.847,0.834) -- (-2.821,0.785) -- (-2.787,0.729) -- (-2.746,0.668) -- (-2.699,0.602) -- (-2.645,0.532) -- (-2.585,0.457) -- (-2.519,0.378) -- cycle;
  \draw[line width=0.8pt] (-2.449,-1.156) -- (-2.469,-1.117) -- (-2.488,-1.076) -- (-2.506,-1.031) -- (-2.521,-0.984) -- (-2.535,-0.935) -- (-2.547,-0.882) -- (-2.557,-0.828) -- (-2.566,-0.771) -- (-2.573,-0.713) -- (-2.577,-0.652) -- (-2.580,-0.590) -- (-2.581,-0.526) -- (-2.580,-0.461) -- (-2.577,-0.394) -- (-2.573,-0.327) -- (-2.566,-0.259) -- (-2.557,-0.190) -- (-2.547,-0.120) -- (-2.535,-0.050) -- (-2.521,0.020) -- (-2.506,0.089) -- (-2.488,0.159) -- (-2.469,0.228) -- (-2.449,0.297);
  \draw[draw opacity=0.22, densely dashed, line width=0.6pt] (-2.746,-1.084) -- (-2.757,-1.074) -- (-2.781,-1.050) -- (-2.802,-1.024) -- (-2.821,-0.995) -- (-2.837,-0.963) -- (-2.850,-0.929) -- (-2.861,-0.892) -- (-2.869,-0.853) -- (-2.875,-0.811) -- (-2.878,-0.768) -- (-2.878,-0.722) -- (-2.876,-0.675) -- (-2.871,-0.625) -- (-2.863,-0.575) -- (-2.853,-0.522) -- (-2.840,-0.468);
  \draw[line width=0.8pt] (-2.449,-1.156) -- (-2.491,-1.159) -- (-2.531,-1.159) -- (-2.569,-1.156) -- (-2.606,-1.150) -- (-2.640,-1.141) -- (-2.673,-1.128) -- (-2.703,-1.113) -- (-2.731,-1.095) -- (-2.746,-1.084);
  \draw[line width=0.8pt] (-2.449,-1.156) -- (-2.384,-1.187) -- (-2.318,-1.215) -- (-2.251,-1.240) -- (-2.182,-1.261) -- (-2.113,-1.279) -- (-2.043,-1.294) -- (-1.973,-1.306) -- (-1.902,-1.314) -- (-1.832,-1.318) -- (-1.761,-1.319) -- (-1.690,-1.317) -- (-1.621,-1.311) -- (-1.551,-1.301) -- (-1.483,-1.289) -- (-1.415,-1.273) -- (-1.349,-1.253) -- (-1.284,-1.230) -- (-1.220,-1.204) -- (-1.158,-1.175) -- (-1.099,-1.143) -- (-1.041,-1.108) -- (-0.985,-1.069) -- (-0.931,-1.028) -- (-0.880,-0.985);
  \draw[figteal, draw opacity=0.28, densely dashed, line width=0.65pt] (-2.867,0.972) -- (-2.863,0.976) -- (-2.853,0.982) -- (-2.840,0.985);
  \draw[figteal, line width=0.95pt] (-2.449,0.297) -- (-2.491,0.345) -- (-2.531,0.392) -- (-2.569,0.437) -- (-2.606,0.482) -- (-2.640,0.526) -- (-2.673,0.568) -- (-2.703,0.608) -- (-2.731,0.647) -- (-2.757,0.684) -- (-2.781,0.720) -- (-2.802,0.753) -- (-2.821,0.785) -- (-2.837,0.814) -- (-2.850,0.842) -- (-2.861,0.867) -- (-2.869,0.890) -- (-2.875,0.910) -- (-2.878,0.928) -- (-2.878,0.944) -- (-2.876,0.957) -- (-2.871,0.968) -- (-2.867,0.972);
  \draw[figteal, line width=0.95pt] (-2.449,0.297) -- (-2.384,0.317) -- (-2.318,0.336) -- (-2.251,0.354) -- (-2.182,0.371) -- (-2.113,0.387) -- (-2.043,0.402) -- (-1.973,0.416) -- (-1.902,0.429) -- (-1.832,0.440) -- (-1.761,0.451) -- (-1.690,0.460) -- (-1.621,0.469) -- (-1.551,0.476) -- (-1.483,0.481) -- (-1.415,0.486) -- (-1.349,0.489) -- (-1.284,0.491) -- (-1.220,0.492) -- (-1.158,0.491) -- (-1.099,0.489) -- (-1.041,0.486) -- (-0.985,0.481) -- (-0.931,0.475) -- (-0.880,0.468);
  \draw[draw opacity=0.22, densely dashed, line width=0.6pt] (-2.840,-0.468) -- (-2.874,-0.406) -- (-2.906,-0.342) -- (-2.934,-0.277) -- (-2.960,-0.212) -- (-2.984,-0.146) -- (-3.004,-0.080) -- (-3.021,-0.013) -- (-3.035,0.053) -- (-3.046,0.120) -- (-3.054,0.186) -- (-3.058,0.251) -- (-3.060,0.316) -- (-3.058,0.380) -- (-3.054,0.443) -- (-3.046,0.505) -- (-3.035,0.566) -- (-3.021,0.625) -- (-3.004,0.682) -- (-2.984,0.738) -- (-2.960,0.792) -- (-2.934,0.843) -- (-2.906,0.893) -- (-2.874,0.940) -- (-2.840,0.985);
  \draw[draw opacity=0.22, densely dashed, line width=0.6pt] (-2.840,-0.468) -- (-2.789,-0.475) -- (-2.735,-0.481) -- (-2.679,-0.486) -- (-2.621,-0.489) -- (-2.562,-0.491) -- (-2.500,-0.492) -- (-2.436,-0.491) -- (-2.371,-0.489) -- (-2.305,-0.486) -- (-2.237,-0.481) -- (-2.169,-0.476) -- (-2.099,-0.469) -- (-2.030,-0.460) -- (-1.959,-0.451) -- (-1.888,-0.440) -- (-1.818,-0.429) -- (-1.747,-0.416) -- (-1.677,-0.402) -- (-1.607,-0.387) -- (-1.538,-0.371) -- (-1.469,-0.354) -- (-1.402,-0.336) -- (-1.336,-0.317) -- (-1.271,-0.297);
  \draw[figteal, draw opacity=0.28, densely dashed, line width=0.65pt] (-2.840,0.985) -- (-2.789,1.028) -- (-2.735,1.069) -- (-2.679,1.108) -- (-2.621,1.143) -- (-2.562,1.175) -- (-2.500,1.204) -- (-2.436,1.230) -- (-2.371,1.253) -- (-2.305,1.273) -- (-2.237,1.289) -- (-2.169,1.301) -- (-2.099,1.311) -- (-2.030,1.317) -- (-1.959,1.319) -- (-1.888,1.318) -- (-1.818,1.314) -- (-1.747,1.306) -- (-1.677,1.294) -- (-1.607,1.279) -- (-1.538,1.261) -- (-1.469,1.240) -- (-1.402,1.215) -- (-1.336,1.187) -- (-1.271,1.156);
  \draw[figcoral, line width=1.25pt] (-0.880,-0.985) -- (-0.846,-0.940) -- (-0.814,-0.893) -- (-0.786,-0.843) -- (-0.760,-0.792) -- (-0.736,-0.738) -- (-0.716,-0.682) -- (-0.699,-0.625) -- (-0.685,-0.566) -- (-0.674,-0.505) -- (-0.666,-0.443) -- (-0.662,-0.380) -- (-0.660,-0.316) -- (-0.662,-0.251) -- (-0.666,-0.186) -- (-0.674,-0.120) -- (-0.685,-0.053) -- (-0.699,0.013) -- (-0.716,0.080) -- (-0.736,0.146) -- (-0.760,0.212) -- (-0.786,0.277) -- (-0.814,0.342) -- (-0.846,0.406) -- (-0.880,0.468);
  \draw[draw opacity=0.22, densely dashed, line width=0.6pt] (-0.853,-0.972) -- (-0.849,-0.968) -- (-0.844,-0.957) -- (-0.842,-0.944) -- (-0.842,-0.928) -- (-0.845,-0.910) -- (-0.851,-0.890) -- (-0.859,-0.867) -- (-0.870,-0.842) -- (-0.883,-0.814) -- (-0.899,-0.785) -- (-0.918,-0.753) -- (-0.939,-0.720) -- (-0.963,-0.684) -- (-0.989,-0.647) -- (-1.017,-0.608) -- (-1.047,-0.568) -- (-1.080,-0.526) -- (-1.114,-0.482) -- (-1.151,-0.437) -- (-1.189,-0.392) -- (-1.229,-0.345) -- (-1.271,-0.297);
  \draw[line width=0.8pt] (-0.880,-0.985) -- (-0.867,-0.982) -- (-0.857,-0.976) -- (-0.853,-0.972);
  \draw[figteal, draw opacity=0.28, densely dashed, line width=0.65pt] (-0.974,1.084) -- (-0.989,1.095) -- (-1.017,1.113) -- (-1.047,1.128) -- (-1.080,1.141) -- (-1.114,1.150) -- (-1.151,1.156) -- (-1.189,1.159) -- (-1.229,1.159) -- (-1.271,1.156);
  \draw[figteal, line width=0.95pt] (-0.880,0.468) -- (-0.867,0.522) -- (-0.857,0.575) -- (-0.849,0.625) -- (-0.844,0.675) -- (-0.842,0.722) -- (-0.842,0.768) -- (-0.845,0.811) -- (-0.851,0.853) -- (-0.859,0.892) -- (-0.870,0.929) -- (-0.883,0.963) -- (-0.899,0.995) -- (-0.918,1.024) -- (-0.939,1.050) -- (-0.963,1.074) -- (-0.974,1.084);
  \draw[draw opacity=0.22, densely dashed, line width=0.6pt] (-1.271,-0.297) -- (-1.251,-0.228) -- (-1.232,-0.159) -- (-1.214,-0.089) -- (-1.199,-0.020) -- (-1.185,0.050) -- (-1.173,0.120) -- (-1.163,0.190) -- (-1.154,0.259) -- (-1.147,0.327) -- (-1.143,0.394) -- (-1.140,0.461) -- (-1.139,0.526) -- (-1.140,0.590) -- (-1.143,0.652) -- (-1.147,0.713) -- (-1.154,0.771) -- (-1.163,0.828) -- (-1.173,0.882) -- (-1.185,0.935) -- (-1.199,0.984) -- (-1.214,1.031) -- (-1.232,1.076) -- (-1.251,1.117) -- (-1.271,1.156);
  \fill (-2.449,-1.156) circle (1.35pt);
  \fill (-2.449,0.297) circle (1.35pt);
  \fill[fill opacity=0.25] (-2.840,-0.468) circle (1.05pt);
  \fill[fill opacity=0.25] (-2.840,0.985) circle (1.05pt);
  \fill (-0.880,-0.985) circle (1.35pt);
  \fill (-0.880,0.468) circle (1.35pt);
  \fill[fill opacity=0.25] (-1.271,-0.297) circle (1.05pt);
  \fill[fill opacity=0.25] (-1.271,1.156) circle (1.05pt);
  \fill[figcoral] (-1.860,1.258) circle (1.5pt);
  \node[above, figcoral, font=\tiny] at (-1.860,1.298) {$e_3$};
  \node[below] at (-1.860,-1.540) {\textbf{(a)} $k=1$ (cube)};
  \draw[->, line width=0.85pt] (-0.28, 0.05) -- (0.28, 0.05) node[midway, above, font=\tiny] {$A_k$};
  \draw[draw opacity=0.35, thin] (1.860,0.000) circle (1.400);
  \draw[draw opacity=0.18, densely dotted] (3.246,-0.085) -- (3.260,-0.005) -- (3.260,-0.000);
  \draw[draw opacity=0.18, densely dotted] (0.460,0.000) -- (0.470,-0.075) -- (0.505,-0.154) -- (0.562,-0.230) -- (0.642,-0.302) -- (0.742,-0.369) -- (0.861,-0.430) -- (0.998,-0.484) -- (1.149,-0.529) -- (1.313,-0.565) -- (1.486,-0.591) -- (1.665,-0.608) -- (1.848,-0.614) -- (2.031,-0.609) -- (2.211,-0.594) -- (2.384,-0.569) -- (2.549,-0.534) -- (2.703,-0.490) -- (2.841,-0.438) -- (2.963,-0.378) -- (3.066,-0.311) -- (3.149,-0.240) -- (3.209,-0.164) -- (3.246,-0.085);
  \fill[figcoral, fill opacity=0.18] (0.805,-0.063) -- (0.952,-0.067) -- (1.118,-0.071) -- (1.300,-0.072) -- (1.494,-0.073) -- (1.696,-0.071) -- (1.902,-0.068) -- (2.107,-0.064) -- (2.306,-0.058) -- (2.496,-0.051) -- (2.672,-0.043) -- (2.830,-0.034) -- (2.968,-0.024) -- (3.081,-0.014) -- (3.169,-0.003) -- (3.194,0.055) -- (3.213,0.113) -- (3.225,0.170) -- (3.230,0.227) -- (3.228,0.282) -- (3.219,0.336) -- (3.204,0.388) -- (3.181,0.438) -- (3.152,0.486) -- (3.117,0.532) -- (3.075,0.574) -- (3.028,0.614) -- (2.974,0.651) -- (2.915,0.685) -- (2.768,0.796) -- (2.602,0.890) -- (2.420,0.965) -- (2.226,1.019) -- (2.024,1.050) -- (1.818,1.059) -- (1.613,1.046) -- (1.414,1.009) -- (1.224,0.951) -- (1.048,0.872) -- (0.890,0.774) -- (0.752,0.659) -- (0.639,0.531) -- (0.551,0.390) -- (0.526,0.366) -- (0.507,0.340) -- (0.495,0.312) -- (0.490,0.283) -- (0.492,0.252) -- (0.501,0.219) -- (0.516,0.186) -- (0.539,0.152) -- (0.568,0.117) -- (0.603,0.082) -- (0.645,0.046) -- (0.692,0.010) -- (0.746,-0.027) -- cycle;
  \draw[line width=0.8pt] (0.805,-0.685) -- (0.800,-0.662) -- (0.795,-0.638) -- (0.790,-0.614) -- (0.786,-0.589) -- (0.783,-0.565) -- (0.780,-0.540) -- (0.777,-0.515) -- (0.775,-0.489) -- (0.773,-0.464) -- (0.772,-0.438) -- (0.772,-0.412) -- (0.771,-0.386) -- (0.772,-0.360) -- (0.772,-0.333) -- (0.773,-0.307) -- (0.775,-0.280) -- (0.777,-0.253) -- (0.780,-0.226) -- (0.783,-0.199) -- (0.786,-0.172) -- (0.790,-0.145) -- (0.795,-0.117) -- (0.800,-0.090) -- (0.805,-0.063);
  \draw[draw opacity=0.22, densely dashed, line width=0.6pt] (0.503,-0.346) -- (0.499,-0.327) -- (0.494,-0.295) -- (0.491,-0.264) -- (0.490,-0.231) -- (0.492,-0.199) -- (0.496,-0.165) -- (0.503,-0.132) -- (0.511,-0.099) -- (0.522,-0.065) -- (0.536,-0.031) -- (0.551,0.003);
  \draw[line width=0.8pt] (0.805,-0.685) -- (0.770,-0.666) -- (0.737,-0.645) -- (0.705,-0.624) -- (0.676,-0.601) -- (0.648,-0.578) -- (0.623,-0.553) -- (0.600,-0.528) -- (0.579,-0.501) -- (0.560,-0.474) -- (0.543,-0.446) -- (0.529,-0.417) -- (0.516,-0.388) -- (0.507,-0.358) -- (0.503,-0.346);
  \draw[line width=0.8pt] (0.805,-0.685) -- (0.888,-0.752) -- (0.978,-0.813) -- (1.074,-0.868) -- (1.177,-0.917) -- (1.284,-0.959) -- (1.396,-0.994) -- (1.511,-1.022) -- (1.628,-1.042) -- (1.747,-1.055) -- (1.868,-1.059) -- (1.988,-1.056) -- (2.107,-1.046) -- (2.224,-1.027) -- (2.339,-1.001) -- (2.450,-0.967) -- (2.556,-0.927) -- (2.658,-0.879) -- (2.754,-0.825) -- (2.843,-0.765) -- (2.925,-0.699) -- (2.999,-0.628) -- (3.064,-0.553) -- (3.121,-0.473) -- (3.169,-0.390);
  \draw[figteal, draw opacity=0.28, densely dashed, line width=0.65pt] (0.493,0.303) -- (0.496,0.314) -- (0.503,0.331) -- (0.511,0.347) -- (0.522,0.362) -- (0.536,0.376) -- (0.551,0.390);
  \draw[figteal, line width=0.95pt] (0.805,-0.063) -- (0.770,-0.042) -- (0.737,-0.021) -- (0.705,0.000) -- (0.676,0.022) -- (0.648,0.043) -- (0.623,0.064) -- (0.600,0.085) -- (0.579,0.105) -- (0.560,0.126) -- (0.543,0.146) -- (0.529,0.166) -- (0.516,0.186) -- (0.507,0.206) -- (0.499,0.225) -- (0.494,0.244) -- (0.491,0.262) -- (0.490,0.280) -- (0.492,0.297) -- (0.493,0.303);
  \draw[figcoral, line width=1.25pt] (0.805,-0.063) -- (0.888,-0.066) -- (0.978,-0.068) -- (1.074,-0.070) -- (1.177,-0.071) -- (1.284,-0.072) -- (1.396,-0.073) -- (1.511,-0.073) -- (1.628,-0.072) -- (1.747,-0.071) -- (1.868,-0.069) -- (1.988,-0.067) -- (2.107,-0.064) -- (2.224,-0.061) -- (2.339,-0.057) -- (2.450,-0.053) -- (2.556,-0.048) -- (2.658,-0.043) -- (2.754,-0.038) -- (2.843,-0.033) -- (2.925,-0.027) -- (2.999,-0.021) -- (3.064,-0.015) -- (3.121,-0.009) -- (3.169,-0.003);
  \draw[draw opacity=0.22, densely dashed, line width=0.6pt] (0.551,0.003) -- (0.549,0.019) -- (0.547,0.036) -- (0.545,0.052) -- (0.543,0.068) -- (0.541,0.085) -- (0.540,0.101) -- (0.538,0.118) -- (0.537,0.134) -- (0.537,0.150) -- (0.536,0.167) -- (0.536,0.183) -- (0.536,0.199) -- (0.536,0.215) -- (0.536,0.231) -- (0.537,0.247) -- (0.537,0.264) -- (0.538,0.280) -- (0.540,0.296) -- (0.541,0.312) -- (0.543,0.327) -- (0.545,0.343) -- (0.547,0.359) -- (0.549,0.375) -- (0.551,0.390);
  \draw[draw opacity=0.22, densely dashed, line width=0.6pt] (0.551,0.003) -- (0.599,0.009) -- (0.656,0.015) -- (0.721,0.021) -- (0.795,0.027) -- (0.877,0.033) -- (0.966,0.038) -- (1.062,0.043) -- (1.164,0.048) -- (1.270,0.053) -- (1.381,0.057) -- (1.496,0.061) -- (1.613,0.064) -- (1.732,0.067) -- (1.852,0.069) -- (1.973,0.071) -- (2.092,0.072) -- (2.209,0.073) -- (2.324,0.073) -- (2.436,0.072) -- (2.543,0.071) -- (2.646,0.070) -- (2.742,0.068) -- (2.832,0.066) -- (2.915,0.063);
  \draw[figteal, draw opacity=0.28, densely dashed, line width=0.65pt] (0.551,0.390) -- (0.599,0.473) -- (0.656,0.553) -- (0.721,0.628) -- (0.795,0.699) -- (0.877,0.765) -- (0.966,0.825) -- (1.062,0.879) -- (1.164,0.927) -- (1.270,0.967) -- (1.381,1.001) -- (1.496,1.027) -- (1.613,1.046) -- (1.732,1.056) -- (1.852,1.059) -- (1.973,1.055) -- (2.092,1.042) -- (2.209,1.022) -- (2.324,0.994) -- (2.436,0.959) -- (2.543,0.917) -- (2.646,0.868) -- (2.742,0.813) -- (2.832,0.752) -- (2.915,0.685);
  \draw[line width=0.8pt] (3.169,-0.390) -- (3.171,-0.375) -- (3.173,-0.359) -- (3.175,-0.343) -- (3.177,-0.327) -- (3.179,-0.312) -- (3.180,-0.296) -- (3.182,-0.280) -- (3.183,-0.264) -- (3.183,-0.247) -- (3.184,-0.231) -- (3.184,-0.215) -- (3.184,-0.199) -- (3.184,-0.183) -- (3.184,-0.167) -- (3.183,-0.150) -- (3.183,-0.134) -- (3.182,-0.118) -- (3.180,-0.101) -- (3.179,-0.085) -- (3.177,-0.068) -- (3.175,-0.052) -- (3.173,-0.036) -- (3.171,-0.019) -- (3.169,-0.003);
  \draw[draw opacity=0.22, densely dashed, line width=0.6pt] (3.227,-0.303) -- (3.228,-0.297) -- (3.230,-0.280) -- (3.229,-0.262) -- (3.226,-0.244) -- (3.221,-0.225) -- (3.213,-0.206) -- (3.204,-0.186) -- (3.191,-0.166) -- (3.177,-0.146) -- (3.160,-0.126) -- (3.141,-0.105) -- (3.120,-0.085) -- (3.097,-0.064) -- (3.072,-0.043) -- (3.044,-0.022) -- (3.015,-0.000) -- (2.983,0.021) -- (2.950,0.042) -- (2.915,0.063);
  \draw[line width=0.8pt] (3.169,-0.390) -- (3.184,-0.376) -- (3.198,-0.362) -- (3.209,-0.347) -- (3.217,-0.331) -- (3.224,-0.314) -- (3.227,-0.303);
  \draw[figteal, draw opacity=0.28, densely dashed, line width=0.65pt] (3.217,0.346) -- (3.213,0.358) -- (3.204,0.388) -- (3.191,0.417) -- (3.177,0.446) -- (3.160,0.474) -- (3.141,0.501) -- (3.120,0.528) -- (3.097,0.553) -- (3.072,0.578) -- (3.044,0.601) -- (3.015,0.624) -- (2.983,0.645) -- (2.950,0.666) -- (2.915,0.685);
  \draw[figteal, line width=0.95pt] (3.169,-0.003) -- (3.184,0.031) -- (3.198,0.065) -- (3.209,0.099) -- (3.217,0.132) -- (3.224,0.165) -- (3.228,0.199) -- (3.230,0.231) -- (3.229,0.264) -- (3.226,0.295) -- (3.221,0.327) -- (3.217,0.346);
  \draw[draw opacity=0.22, densely dashed, line width=0.6pt] (2.915,0.063) -- (2.920,0.090) -- (2.925,0.117) -- (2.930,0.145) -- (2.934,0.172) -- (2.937,0.199) -- (2.940,0.226) -- (2.943,0.253) -- (2.945,0.280) -- (2.947,0.307) -- (2.948,0.333) -- (2.948,0.360) -- (2.949,0.386) -- (2.948,0.412) -- (2.948,0.438) -- (2.947,0.464) -- (2.945,0.489) -- (2.943,0.515) -- (2.940,0.540) -- (2.937,0.565) -- (2.934,0.589) -- (2.930,0.614) -- (2.925,0.638) -- (2.920,0.662) -- (2.915,0.685);
  \fill (0.805,-0.685) circle (1.35pt);
  \fill (0.805,-0.063) circle (1.35pt);
  \fill[fill opacity=0.25] (0.551,0.003) circle (1.05pt);
  \fill[fill opacity=0.25] (0.551,0.390) circle (1.05pt);
  \fill (3.169,-0.390) circle (1.35pt);
  \fill (3.169,-0.003) circle (1.35pt);
  \fill[fill opacity=0.25] (2.915,0.063) circle (1.05pt);
  \fill[fill opacity=0.25] (2.915,0.685) circle (1.05pt);
  \fill[figcoral] (1.860,1.258) circle (1.5pt);
  \node[above, figcoral, font=\tiny] at (1.860,1.298) {$e_3$};
  \node[right, font=\tiny] at (3.300,-0.120) {$+e_1$};
  \node[below left, font=\tiny] at (0.540,-0.380) {$-e_1$};
  \node[below] at (1.860,-1.540) {\textbf{(b)} $k=2.2$ ($R_{\max}\to\frac{\pi}{2}$)};
\end{tikzpicture}
}

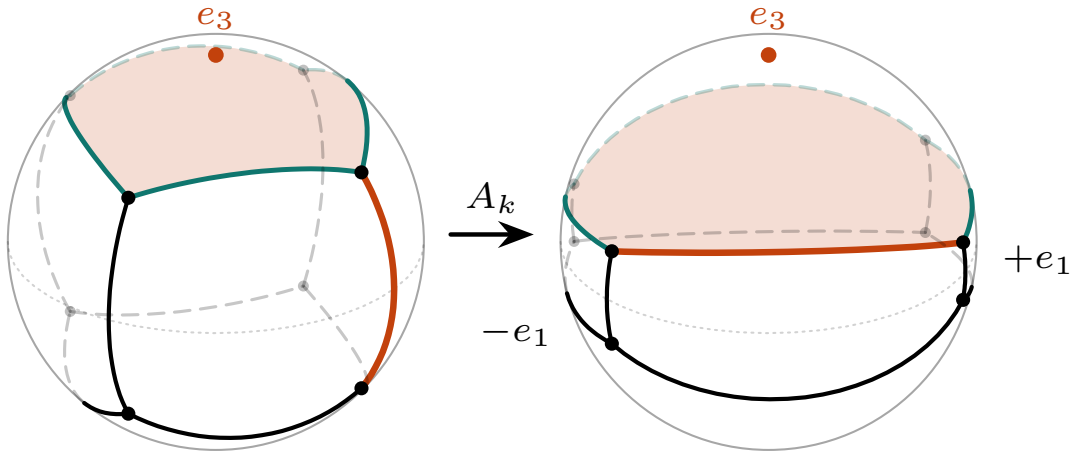
\captionof{figure}{Adversarial linear map $A_k(x_1, x_2, x_3) = (k^2 x_1, k x_2, x_3)$ on a rotated cube projected onto~$S^2$.
As $k$ increases, vertices cluster near $\pm e_1$, crossing edges stretch toward~$\pi$, and the shaded facet around~$e_3$ approaches an open hemisphere ($R_{\max} \to \pi/2$).}
\label{fig:adversarial-stretch}
\end{minipage}
\medskip

\begin{proof}
Pick a facet~$F_0$ of~$P$. After a translation of~$P$ keeping $0 \in \operatorname{int}(P)$ and a rotation in $\operatorname{SO}(N)$, we may assume that $F_0$ lies in the hyperplane $\{x_N = c\}$ for some $c > 0$, with $q := (0, \dots, 0, c) \in \operatorname{int}(F_0)$.
Thus there exists $\delta > 0$ such that every boundary point $(y_1, \dots, y_{N-1}, c) \in \partial F_0$ satisfies $\|y\| \ge \delta$. Choose an edge $(a, b) \subset \partial F_0$. Because the segment $[a, b]$ misses~$q$, after rotating in the $(x_1, \dots, x_{N-1})$-hyperplane we may assume that $a_1 > 0$, $b_1 > 0$, and no vertex of~$P$ lies in $\{x_1 = 0\}$.

Define, for each integer $k \ge 1$, the linear isomorphism $A_k \colon \R^N \to \R^N$ by
\begin{equation*}
    A_k(x_1, x_2, \dots, x_{N-1}, x_N) := (k^2 x_1, k x_2, \dots, k x_{N-1}, x_N),
\end{equation*}
and set $P_k := A_k(P)$.
Notice that $A_k \in \operatorname{GL}_N(\R)$ fixes the origin, hence each~$P_k$ is a convex $N$-polytope combinatorially isomorphic to~$P$ with $0 \in \operatorname{int}(P_k)$, so its edges project radially to minimizing great-circle arcs of~$G_k \subset S^{N-1}$.

First, for every vertex $v \in V(P)$, the unit vector $A_k(v)/\|A_k(v)\|$ converges to $+e_1 = (1, 0, \dots, 0)$ if $v_1 > 0$ and to $-e_1$ if $v_1 < 0$, at spherical distance $O(1/k)$.
Thus the edge $(a, b)$ with $a_1, b_1 > 0$ has spherical length $O(1/k)$, giving $L_{\min}(G_k) = O(1/k)$. On the other hand, because $0 \in \operatorname{int}(P)$, some vertex has $v_1 < 0$.
By connectedness of~$G$, at least one edge connects a vertex in $\{x_1 > 0\}$ to one in $\{x_1 < 0\}$, so its spherical length converges to~$\pi$ and $L_{\max}(G_k) \to \pi$. Hence $L_{\max}(G_k)/L_{\min}(G_k) \to \infty$.

Second, every boundary point $z = (k^2 y_1, k y_2, \dots, k y_{N-1}, c) \in \partial(A_k(F_0))$ satisfies $\|z_\perp\|^2 = k^4 y_1^2 + k^2(y_2^2 + \dots + y_{N-1}^2) \ge k^2 \|y\|^2 \ge k^2 \delta^2$.
Therefore its radial projection $p = z/\|z\| \in S^{N-1}$ has $N$th coordinate
\begin{equation*}
    p_N = \frac{c}{\sqrt{\|z_\perp\|^2 + c^2}} \le \frac{c}{\sqrt{k^2 \delta^2 + c^2}} \longrightarrow 0 \qquad \text{as } k \to \infty.
\end{equation*}
Since $e_N = (0, \dots, 0, 1)$ lies in the radial projection of $A_k(F_0)$ and $G_k \subset \mathcal{S}_{N-2}^{(k)}$, we obtain
\begin{equation*}
    \frac{\pi}{2} > R_{\max}(G_k) \ge R_{\max}(\mathcal{S}_{N-2}^{(k)}) \ge d\bigl(e_N, \partial\widehat{F}_0^{(k)}\bigr) \ge \arccos\left(\frac{c}{\sqrt{k^2 \delta^2 + c^2}}\right) \longrightarrow \frac{\pi}{2}.
\end{equation*}
Because $R \tan R \to +\infty$ as $R$ approaches $\pi/2$ from below, for all sufficiently large~$k$ both $R_{\max}(\mathcal{S}_{N-2}^{(k)}) \tan R_{\max}(\mathcal{S}_{N-2}^{(k)})$ and $R_{\max}(G_k) \tan R_{\max}(G_k)$ exceed $N - 2$.
\end{proof}

\section{Magnetic uniformization flows and Riesz \texorpdfstring{$s$}{s}-energy minimizers on \texorpdfstring{$S^{N-1}$}{S(N-1)}}
\label{sec:magnetic-flow}

Section~\ref{sec:simplices-adversarial} showed that adversarial linear deformations break the pointwise Bakry--\'Emery threshold~\eqref{eq:be-constraint} in every dimension, and that for the $1$-skeleton~$G$ even the regular $N$-simplex fails~\eqref{eq:be-constraint}.
We now study a repulsive geometric flow based on the Riesz $s$-energy to distribute vertices uniformly on~$S^{N-1}$, prove convergence of trajectories to stationary configurations, and show that, when $s > N - 1$, dense Riesz $s$-energy minimizers restore~\eqref{eq:be-constraint} for the $1$-skeleton~$G$ while driving the global $\LSI$ constant~$\tilde{\rho}$ to~$N - 2$.

\subsection{The Riesz \texorpdfstring{$s$}{s}-energy and gradient flow}
\label{subsec:riesz-flow}

Let $X = (x_1, \dots, x_V) \in (S^{N-1})^V$ denote an ordered configuration of $V \ge N + 1$ vertices on~$S^{N-1}$.
The configuration space $M := (S^{N-1})^V$ is a compact real-analytic Riemannian manifold. Let
\begin{equation*}
    \mathfrak{D} := \{X \in M \mid x_i = x_j \text{ for some } i \neq j\}
\end{equation*}
be the collision set.

\begin{definition}[Riesz $s$-energy]
\label{def:riesz-energy}
Let $s > 0$. The \emph{Riesz $s$-energy} $E_s \colon M \setminus \mathfrak{D} \to \R$ is defined by
\begin{equation}
\label{eq:riesz-s-energy}
    E_s(X) := \sum_{1 \le i < j \le V} \|x_i - x_j\|^{-s},
\end{equation}
where $\|\cdot\|$ denotes the ambient Euclidean norm on~$\R^N$.
\end{definition}

Writing each summand as $\|x_i - x_j\|^{-s} = (\|x_i - x_j\|^2)^{-s/2}$, we note that $\|x_i - x_j\|^2$ is a strictly positive real-analytic function on the open submanifold $M \setminus \mathfrak{D}$ and that $t \mapsto t^{-s/2}$ is real-analytic on $(0, \infty)$.
Consequently, the finite sum~$E_s$ is real-analytic on $M \setminus \mathfrak{D}$. It penalizes clustered vertices via an inverse-power repulsion and favors well-separated configurations.

\begin{proposition}[Existence of a global minimum]
\label{prop:riesz-min}
Let $V \ge 2$ and $s > 0$. Then the Riesz $s$-energy~$E_s$ attains a global minimum on $M \setminus \mathfrak{D}$.
\end{proposition}

\begin{proof}
The configuration space $M = (S^{N-1})^V$ is compact, and $E_s$ is continuous on $M \setminus \mathfrak{D}$.
Extending $E_s$ to~$M$ by setting $E_s(X) := +\infty$ for $X \in \mathfrak{D}$, we observe that $E_s(X) \to +\infty$ as $X$ approaches~$\mathfrak{D}$ (that is, as $\|x_i - x_j\| \to 0$ for some $i \neq j$).
Therefore the extended function~$E_s$ is lower semicontinuous on the compact space~$M$, so it attains a finite global minimum at a collision-free configuration in $M \setminus \mathfrak{D}$.
\end{proof}

\begin{definition}[Magnetic uniformization flow]
\label{def:magnetic-flow}
The \emph{magnetic uniformization flow} is the negative gradient flow of the Riesz $s$-energy on $M \setminus \mathfrak{D}$:
\begin{equation}
\label{eq:magnetic-flow}
    \frac{dx_i}{dt} = -\nabla_{S^{N-1}} E_s(X)_{x_i}, \qquad i = 1, \dots, V,
\end{equation}
where $\nabla_{S^{N-1}}$ denotes the orthogonal projection of the Euclidean gradient onto the tangent space $T_{x_i} S^{N-1}$.
\end{definition}

\begin{lemma}[Energy dissipation]
\label{lem:energy-dissipation}
Along any trajectory $X(t)$ of~\eqref{eq:magnetic-flow} starting in $M \setminus \mathfrak{D}$, the Riesz $s$-energy $E_s(X(t))$ is non-increasing, and strictly decreasing away from critical points.
\end{lemma}

\begin{proof}
Differentiating $E_s(X(t))$ with respect to~$t$ and applying~\eqref{eq:magnetic-flow} gives
\begin{equation*}
    \frac{d}{dt} E_s(X(t)) = -\sum_{i=1}^V \bigl\|\nabla_{S^{N-1}} E_s(X(t))_{x_i}\bigr\|^2 \le 0,
\end{equation*}
with equality if and only if $\nabla_{S^{N-1}} E_s(X(t)) = 0$.
\end{proof}

\subsection{Convergence via the \L ojasiewicz inequality}
\label{subsec:lojasiewicz}

To establish convergence of trajectories of~\eqref{eq:magnetic-flow} to a single limiting configuration, we recall the \L ojasiewicz gradient inequality~\cite{Lojasiewicz:63} and its gradient-flow application due to Simon~\cite{Simon:83}.

\begin{theorem}[\L ojasiewicz inequality~\cite{Lojasiewicz:63}]
\label{thm:lojasiewicz}
Let $f \colon U \to \R$ be a real-analytic function on an open subset~$U$ of a real-analytic Riemannian manifold, and let $x^* \in U$ be a critical point with $\nabla f(x^*) = 0$. Then there exist a constant $C > 0$, a neighborhood $W \subset U$ of~$x^*$, and an exponent $\theta \in [1/2, 1)$ such that
\begin{equation*}
    \|\nabla f(x)\| \ge C\,|f(x) - f(x^*)|^\theta \qquad \text{for all } x \in W.
\end{equation*}
\end{theorem}

Let $X(t)$ solve the gradient flow $dX/dt = -\nabla E_s(X(t))$ with initial configuration $X(0) \in M \setminus \mathfrak{D}$.
By \cref{lem:energy-dissipation}, $E_s(X(t))$ decreases monotonically and is bounded below by the global minimum from \cref{prop:riesz-min}, so $E^* := \lim_{t \to \infty} E_s(X(t))$ exists and is finite.
Because $E_s \to +\infty$ on~$\mathfrak{D}$, the trajectory remains inside the compact sublevel set $\{X \in M \mid E_s(X) \le E_s(X(0))\} \subset M \setminus \mathfrak{D}$ for all $t \ge 0$. Hence the $\omega$-limit set of $X(t)$ is non-empty, compact, and consists of critical points of~$E_s$ at level~$E^*$.

\begin{proposition}[Trajectory convergence]
\label{prop:flow-convergence}
Every trajectory $X(t)$ of~\eqref{eq:magnetic-flow} starting at an initial configuration $X(0) \in M \setminus \mathfrak{D}$ converges as $t \to \infty$ to a unique stationary configuration $X^* \in M \setminus \mathfrak{D}$.
\end{proposition}

\begin{proof}
Let $X^* \in M \setminus \mathfrak{D}$ be an accumulation point of $X(t)$, so that $\nabla E_s(X^*) = 0$ and $E_s(X^*) = E^*$. By \cref{thm:lojasiewicz}, there exist $C > 0$, $\theta \in [1/2, 1)$, and a neighborhood~$W \subset M \setminus \mathfrak{D}$ of~$X^*$ such that
\begin{equation}
\label{eq:loja-applied}
    \|\nabla E_s(X)\| \ge C\bigl(E_s(X) - E^*\bigr)^\theta \qquad \text{for all } X \in W.
\end{equation}
If $E_s(X(t_0)) = E^*$ for some~$t_0$, then $X(t)$ is constant for $t \ge t_0$ by \cref{lem:energy-dissipation}.
Assume therefore that $E_s(X(t)) > E^*$ for all $t \ge 0$. On any time interval where $X(t) \in W$, differentiating $(E_s(X(t)) - E^*)^{1-\theta}$ and using $\frac{d}{dt} E_s(X(t)) = -\|\nabla E_s(X(t))\|^2$ yields
\begin{align*}
    -\frac{d}{dt}\bigl(E_s(X(t)) - E^*\bigr)^{1-\theta}
    &= (1 - \theta)\frac{\|\nabla E_s(X(t))\|^2}{\bigl(E_s(X(t)) - E^*\bigr)^\theta} \\
    &\ge (1 - \theta)C\,\|\nabla E_s(X(t))\| = (1 - \theta)C \left\|\frac{dX}{dt}\right\|,
\end{align*}
where the inequality uses~\eqref{eq:loja-applied}.

Choose $T_0 \ge 0$ sufficiently large that $X(T_0)$ lies in a small ball $B_\delta(X^*) \subset W$ and $(E_s(X(T_0)) - E^*)^{1-\theta} / (C(1 - \theta)) < \delta / 2$.
Integrating the differential inequality shows that the trajectory cannot leave~$W$ for $t \ge T_0$, and hence has finite total length:
\begin{equation*}
    \int_{T_0}^\infty \left\|\frac{dX}{dt}\right\| dt \le \frac{1}{C(1 - \theta)}\bigl(E_s(X(T_0)) - E^*\bigr)^{1-\theta} < \infty.
\end{equation*}
Whenever $t_2 > t_1 > T \ge T_0$, the Riemannian distance~$d_M$ on~$M$ satisfies
\begin{equation*}
    d_M\bigl(X(t_1), X(t_2)\bigr) \le \int_{t_1}^{t_2} \left\|\frac{dX}{dt}\right\| dt \le \int_T^\infty \left\|\frac{dX}{dt}\right\| dt.
\end{equation*}
Because the tail integral vanishes as $T \to \infty$, the curve $X(t)$ is Cauchy as $t \to \infty$.
Since~$M$ is compact and therefore complete, the limit $\lim_{t \to \infty} X(t) = X^*$ exists and is unique.
\end{proof}

\begin{remark}[Critical points versus global minima]
\label{rem:critical-vs-min}
\Cref{prop:flow-convergence} guarantees convergence to a stationary point~$X^*$ of~$E_s$, which need not be a global minimum.
For example, $V$ equally spaced points on the equator of~$S^2$ form an unstable critical point of~$E_s$ with covering radius~$\pi/2$.
In general, obtaining global covering bounds requires either starting in the basin of attraction of a global minimizer or passing directly to global Riesz $s$-energy minimizers.
\end{remark}

\subsection{Covering radius and asymptotic Bakry--\'Emery positivity}
\label{subsec:covering-asymptotic}

To bound the maximal spherical distance $R_{\max}(G') = \max_{x \in S^{N-1}} d(x, G')$ of a polytopal graph~$G'$ built on a vertex set $X \subset S^{N-1}$, we use the covering radius.

\medskip
\noindent\begin{minipage}[t]{0.49\textwidth}
\setlength{\parindent}{12pt}
\begin{definition}[Covering radius]
\label{def:covering-radius}
The \emph{covering radius} of a finite point set $X \subset S^{N-1}$ is
\begin{equation*}
    h(X) := \max_{y \in S^{N-1}} \min_{x_i \in X} d(y, x_i).
\end{equation*}
\end{definition}

Because every vertex of~$X$ belongs to~$G'$, the distance from any point $y \in S^{N-1}$ to~$G'$ is at most its distance to the nearest vertex in~$X$ (\cref{fig:riesz-covering}):
\begin{equation}
\label{eq:inradius-covering}
    R_{\max}(G') \le h(X).
\end{equation}
When $s > N - 1$, global Riesz $s$-energy minimizers on~$S^{N-1}$ are asymptotically uniformly distributed and quasi-uniform~\cite{HardinSaff:05, BorodachovHardinSaff:19}. Their covering radii shrink at the optimal rate $h(X_V^*) = O(V^{-1/(N-1)})$, which together with~\eqref{eq:inradius-covering} yields the next theorem.
\end{minipage}\hfill%
\begin{minipage}[t]{0.48\textwidth}
\vspace{0pt}\centering
\resizebox{\linewidth}{!}{%

}
\captionof{figure}{Numerically minimized Riesz $3$-energy configuration $X_{24}^* \subset S^2$ (snub cube, $V = 24$, $E = 60$, $F = 38$) and its projected $1$-skeleton~$G'$.
The maximal empty cap of radius $h(X^*)$ centered at~$y^*$ (dashed) encloses the inscribed face circle of radius $R_{\max}(G')$ (solid), illustrating $R_{\max}(G') \le h(X^*)$.}
\label{fig:riesz-covering}
\end{minipage}
\medskip

\begin{theorem}[Pointwise Bakry--\'Emery positivity and optimal $\LSI$ limit for dense Riesz $s$-energy minimizers]
\label{thm:uniformized-be}
Let $N \ge 3$ and $s > N - 1$. Consider, for each $V \ge N + 1$, a global minimizer $X_V^* \subset S^{N-1}$ of the Riesz $s$-energy~$E_s$, and let $G_V'$ be the radially projected $1$-skeleton of the convex hull of~$X_V^*$.
Then there exists a constant $C_{N,s} > 0$ such that
\begin{equation*}
    R_{\max}(G_V') \le h(X_V^*) \le C_{N,s}\,V^{-1/(N-1)}.
\end{equation*}
Consequently:
\begin{enumerate}[label=(\textit{\roman*})]
    \item There exists $V_0 = V_0(N, s)$ such that for every $V \ge V_0$, the pointwise Bakry--\'Emery condition $R_{\max}(G_V') \tan R_{\max}(G_V') < N - 2$ holds on $S^{N-1} \setminus \Cut(G_V')$, with regular-locus curvature bound $\rho(G_V') \to N - 2$ as $V \to \infty$.
    \item The global continuous $\LSI$ and Talagrand constant from \cref{thm:global-lsi}, given by $\tilde{\rho}(G_V') = (N - 2)e^{-R_{\max}(G_V')^2/2}$, converges to the optimal round-sphere constant $N - 2$ as $V \to \infty$.
\end{enumerate}
\end{theorem}

\begin{proof}
When $s > N - 1$, the covering-radius theorem for Riesz $s$-energy minimizers on~$S^{N-1}$~\cite{BorodachovHardinSaff:19} provides a constant $C_{N,s} > 0$, depending only on~$N$ and~$s$, such that $h(X_V^*) \le C_{N,s}\,V^{-1/(N-1)}$ for all $V \ge N + 1$. Once~$V$ is sufficiently large, the covering radius satisfies $h(X_V^*) < \pi/2$, so the convex hull of~$X_V^*$ encloses the origin and $G_V'$ is well-defined with $R_{\max}(G_V') \le h(X_V^*)$ by~\eqref{eq:inradius-covering}.
As $V \to \infty$, we have $R_{\max}(G_V') \to 0$, so $R_{\max}(G_V') \tan R_{\max}(G_V') \to 0 < N - 2$, yielding $\rho(G_V') = (N - 2) - R_{\max}(G_V') \tan R_{\max}(G_V') \to N - 2$ and $\tilde{\rho}(G_V') = (N - 2)e^{-R_{\max}(G_V')^2/2} \to N - 2$.
\end{proof}

\section{Obstruction to combinatorial Bonnet--Myers bounds from continuous LSIs}
\label{sec:obstruction-continuous-lsi}

Having proved in \cref{thm:global-lsi} that the weighted spherical measure $d\nu = Z^{-1} e^{-V(x)}\,d\Vol$ satisfies a global continuous logarithmic Sobolev inequality $\LSI(\tilde{\rho})$ with $\tilde{\rho} > 0$ (and, for fine graphs, pointwise positivity $\Ric_V \ge \rho g > 0$ on $S^{N-1} \setminus \Cut(G)$), we now ask whether this continuous inequality implies a combinatorial Bonnet--Myers bound for the combinatorial diameter~$\Delta(G)$ (the maximal number of edges in a shortest path between two vertices of~$G$), analogous to the discrete bound of Liu, M\"unch, and Peyerimhoff~\cite[Corollary~2.2]{LiuMunchPeyerimhoff:18}:
\begin{equation}
\label{eq:lmp-bonnet-myers-recall}
    \Delta(G) \le \frac{2\,\Deg_{\max}(G)}{K}.
\end{equation}
We prove that no such deduction can exist.

\subsection{Continuous diameter bounds versus combinatorial distance}
\label{subsec:ledoux-diameter}

A continuous logarithmic Sobolev inequality controls only the \emph{metric} diameter. As proved by Ledoux (see Otto and Villani~\cite[Theorem~4]{OttoVillani:00}), if an $n$-dimensional smooth complete Riemannian manifold~$M$ equipped with its normalized uniform measure satisfies $\LSI(\rho)$ for some $\rho > 0$ and has Ricci curvature bounded below by $-R_0 I_n$ ($R_0 > 0$), then its Riemannian diameter~$D$ satisfies
\begin{equation*}
    D \le C \sqrt{n} \max\left(\frac{1}{\sqrt{\rho}}, \frac{R_0}{\rho}\right).
\end{equation*}
When a polytopal graph is embedded in~$S^{N-1}$ (dimension $n = N - 1$), the ambient Riemannian distance between any two points is already bounded by~$\pi$, and our weighted measures $d\nu$ have densities uniformly comparable to the uniform measure within factors $e^{\pm R_{\max}^2/2}$. The ambient metric $d_{S^{N-1}}(x, y)$, however, carries no control over the combinatorial path metric $d_G(x, y)$ counting edge traversals.

\subsection{The subdivided icosahedron counterexample}
\label{subsec:refinement-counterexample}

Iterative midpoint subdivision of the regular icosahedron separates continuous hypercontractivity from combinatorial diameter (\cref{fig:subdivided-icosahedron}).

\medskip
\noindent\begin{minipage}[t]{0.49\textwidth}
\setlength{\parindent}{12pt}
\begin{proposition}[Divergent combinatorial diameter under uniform continuous $\LSI$]
\label{prop:refinement-counterexample}
There exists a sequence $\{G_k\}_{k \ge 0}$ of radially projected $3$-polytopal graphs on~$S^2$ (\cref{fig:subdivided-icosahedron}) with uniformly bounded maximal vertex degree $\Deg_{\max}(G_k) \le 6$ such that:
\begin{enumerate}[label=(\textit{\roman*})]
    \item Every weighted measure $d\nu_k = Z_k^{-1} e^{-d(\cdot, G_k)^2/2}\,d\Vol$ satisfies the global continuous logarithmic Sobolev inequality $\LSI(\tilde{\rho}_0)$ with uniform constant $\tilde{\rho}_0 \approx 0.9356 > 0$ (and $\tilde{\rho}_k \to 1$ as $k \to \infty$), while the pointwise Bakry--\'Emery bound on $S^2 \setminus \Cut(G_k)$ satisfies $\rho_k \ge \rho_0 \approx 0.8606 > 0$ (and $\rho_k \to 1$).
    \item The combinatorial diameter diverges: $\lim_{k \to \infty} \Delta(G_k) = \infty$.
\end{enumerate}
\end{proposition}
\end{minipage}\hfill%
\begin{minipage}[t]{0.48\textwidth}
\vspace{0pt}\centering
\resizebox{\linewidth}{!}{%

}
\captionof{figure}{Iterative midpoint subdivision of the regular icosahedron on~$S^2$ ($G_0 \to G_1 \to G_2$). The highlighted face incircle shrinks ($R^{(k)} \to 0$), driving $\tilde{\rho}_k \to 1$, while the highlighted shortest graph path doubles at every step ($2 \to 4 \to 8$) with $\Deg_{\max}(G_k) \le 6$.}
\label{fig:subdivided-icosahedron}
\end{minipage}
\medskip

\begin{proof}
Let $G_0$ be the $1$-skeleton of the regular icosahedron projected radially onto~$S^2$. Inductively construct~$G_k$ ($k \ge 1$, a geodesic dome triangulation) by subdividing every triangular face of~$G_{k-1}$ into four smaller triangles via edge midpoints and projecting the new vertices radially onto~$S^2$.

By \cref{lem:icosahedron-inradius}, the maximal face inradius of~$G_0$ equals $R^{(0)} \approx 0.3649$, so $R^{(0)} \tan R^{(0)} \approx 0.1394 < 1$ and $e^{-(R^{(0)})^2/2} \approx 0.9356$.
Because subdivision shrinks the maximal face inradius monotonically with $R^{(k)} \to 0$, \cref{thm:global-lsi} implies that every measure~$d\nu_k$ satisfies $\LSI(\tilde{\rho}_k)$ with
\begin{equation*}
    \tilde{\rho}_k = e^{-(R^{(k)})^2/2} \ge \tilde{\rho}_0 := e^{-(R^{(0)})^2/2} \approx 0.9356 > 0,
\end{equation*}
and $\tilde{\rho}_k \to 1$. Similarly, equation~\eqref{eq:global-rho} gives $\rho_k = 1 - R^{(k)} \tan R^{(k)} \ge \rho_0 \approx 0.8606 > 0$ on $S^2 \setminus \Cut(G_k)$ with $\rho_k \to 1$.

Every newly created vertex has degree~$6$, while the twelve original icosahedral vertices retain degree~$5$, so $\Deg_{\max}(G_k) \le 6$ for all $k \ge 0$.
At step~$k$, each original edge of~$G_0$ is subdivided into $2^k$ edges, giving $|V(G_k)| = 10 \cdot 4^k + 2$.
Because $G_k$ is a planar triangulation of~$S^2$ of degree at most~$6$, its combinatorial diameter grows proportionally to $2^k \asymp \sqrt{|V(G_k)|}$, so $\lim_{k \to \infty} \Delta(G_k) = \infty$.
\end{proof}

\Cref{prop:refinement-counterexample} shows that no bound of the form~\eqref{eq:lmp-bonnet-myers-recall} can be deduced from a uniform continuous $\LSI(\tilde{\rho}_0)$ and a uniform degree bound: any such implication would force $\Delta(G_k)$ to remain bounded as $k \to \infty$.
The discrete Bonnet--Myers theorem of Liu, M\"unch, and Peyerimhoff~\cite[Corollary~2.2]{LiuMunchPeyerimhoff:18} requires a strictly positive curvature bound~$K$ for the \emph{discrete} graph Laplacian.
Under iterative subdivision, the discrete curvature constant~$K_k$ must decay to zero (or become negative), even as both the continuous $\LSI$ constant~$\tilde{\rho}_k$ and the regular-locus curvature~$\rho_k$ increase toward~$1$.

\section{Simple convex polytopes with vanishing discrete Bakry--\'Emery curvature}
\label{sec:discrete-counterexample}

We now work directly in the discrete combinatorial setting and determine whether the unweighted $1$-skeleton of every simple finite convex $N$-polytope in~$\R^N$ admits a discrete curvature-dimension condition $\CD(K, \infty)$ with $K > 0$.

\subsection{Combinatorial metric, discrete Laplacian, and heat kernel}
\label{subsec:combinatorial-metric}

A finite convex $N$-polytope in~$\R^N$ is \emph{simple} if every vertex is incident to exactly~$N$ edges. Its $1$-skeleton is therefore an $N$-regular finite graph $G = (V, E)$, with maximal vertex degree $\Deg_{\max}(G) = N$.
We equip~$G$ with the unweighted combinatorial path metric $d(x, y)$, defined as the minimal number of edges in a path between $x, y \in V$, and unit edge weights.

Given a function $f \colon V \to \R$, the unweighted (non-normalized) graph Laplacian~$L_G$ acts at a vertex $x \in V$ by
\begin{equation}
\label{eq:graph-laplacian}
    L_G f(x) := \sum_{y \sim x} \bigl(f(y) - f(x)\bigr),
\end{equation}
where $y \sim x$ denotes adjacency in~$G$.
The simple random walk on~$G$ has transition matrix~$P$ with entries $P(u, v) = 1/d_u$ when $u \sim v$ and~$0$ otherwise, where $d_u$ is the degree of~$u$.
On an $N$-regular connected graph, $P(u, v) = 1/N$ whenever $u \sim v$, and the walk is reversible with respect to the uniform stationary distribution $\pi(v) = 1/|V|$.
The normalized Laplacian $\mathcal{L} := I - P$ has real non-negative eigenvalues $0 = \lambda_0 \le \lambda_1 \le \dots \le \lambda_{|V|-1}$, where the spectral gap~$\lambda_1$ controls convergence to~$\pi$, and generates the continuous-time heat kernel $H_t := e^{-t\mathcal{L}}$ solving $\partial_t (H_t f) = -\mathcal{L}(H_t f)$.

\subsection{Discrete Bakry--\'Emery operators}
\label{subsec:discrete-gamma}

Consider functions $f, g \colon V \to \R$. Recall that the discrete carr\'e du champ operator~$\Gamma$ and iterated operator~$\Gamma_2$ associated with the unweighted graph Laplacian~\eqref{eq:graph-laplacian} are defined at each vertex $x \in V$ by
\begin{align*}
    2\Gamma(f, g)(x) &:= L_G(f \cdot g)(x) - f(x)L_G g(x) - g(x)L_G f(x), \\
    2\Gamma_2(f, g)(x) &:= L_G\Gamma(f, g)(x) - \Gamma(f, L_G g)(x) - \Gamma(g, L_G f)(x).
\end{align*}
We write $\Gamma(f) := \Gamma(f, f)$ and $\Gamma_2(f) := \Gamma_2(f, f)$.
Expanding the first definition yields the discrete squared gradient
\begin{equation*}
    \Gamma(f)(x) = \frac{1}{2} \sum_{y \sim x} \bigl(f(y) - f(x)\bigr)^2.
\end{equation*}

A graph~$G$ satisfies the \emph{discrete curvature-dimension inequality} $\CD(K, \mathcal{N})$ at $x \in V$ for $K \in \R$ and $\mathcal{N} \in (0, \infty]$ if, for all $f \colon V \to \R$,
\begin{equation*}
    \Gamma_2(f)(x) \ge \frac{1}{\mathcal{N}}\bigl(L_G f(x)\bigr)^2 + K\,\Gamma(f)(x).
\end{equation*}
The \emph{Bakry--\'Emery curvature function} $\mathcal{K}_{G,x}(\mathcal{N})$ is the supremum of all~$K$ for which this inequality holds at~$x$.
This function is non-decreasing, concave, and continuous in~$\mathcal{N}$~\cite{CushingLiuPeyerimhoff:20}. At $\mathcal{N} = \infty$, the dimensional term vanishes and $\CD(K, \infty)$ reduces to $\Gamma_2(f)(x) \ge K\,\Gamma(f)(x)$, with optimal local bound $\mathcal{K}_{G,x}(\infty)$. Table~\ref{tab:discrete-operators} summarizes these operators.

\begin{table}[htbp]
\centering
\caption{Discrete Bakry--\'Emery operators for the unweighted graph Laplacian~$L_G$.}
\label{tab:discrete-operators}
\footnotesize
\setlength{\tabcolsep}{4pt}
\begin{tabular}{@{}lll@{}}
\toprule
\textbf{Operator} & \textbf{Definition} & \textbf{Role} \\
\midrule
$L_G f(x)$ & $\sum_{y \sim x} (f(y) - f(x))$ & Unweighted graph Laplacian \\
$2\Gamma(f, g)$ & $L_G(fg) - f L_G g - g L_G f$ & Discrete squared gradient \\
$2\Gamma_2(f, g)$ & $L_G\Gamma(f, g) - \Gamma(f, L_G g) - \Gamma(g, L_G f)$ & Second-order variation \\
$\CD(K, \infty)$ & $\Gamma_2(f) \ge K\,\Gamma(f)$ & Curvature-dimension inequality \\
\bottomrule
\end{tabular}
\end{table}

\subsection{Local matrix representations, upper bounds, and \texorpdfstring{$S_1$}{S1}-out regularity}
\label{subsec:local-matrices}

As shown by Cushing, Liu, and Peyerimhoff~\cite{CushingLiuPeyerimhoff:20}, the curvature $\mathcal{K}_{G,x}(\mathcal{N})$ depends only on the combinatorial $2$-ball $B_2(x) := \{x\} \cup S_1(x) \cup S_2(x)$, where $S_k(x) := \{v \in V \mid d(x, v) = k\}$ is the combinatorial $k$-sphere around~$x$. Associate to each $y \in S_1(x)$ and $z \in S_2(x)$ the local relative degrees:
\begin{enumerate}
    \item $d_y^+$ (out-degree): the number of neighbors of~$y$ in $S_2(x)$.
    \item $d_y^0$ (spherical degree): the number of neighbors of~$y$ in $S_1(x)$.
    \item $d_y^-$ (in-degree): the number of neighbors of~$y$ in $\{x\}$, which equals~$1$.
    \item $d_z^-$ (in-degree of $z \in S_2(x)$): the number of neighbors of~$z$ in $S_1(x)$.
\end{enumerate}

Viewed as quadratic forms on functions supported on $B_2(x)$, the operators $\Gamma$ and $\Gamma_2$ admit explicit symmetric matrix representations~\cite{CushingLiuPeyerimhoff:20}.
On $B_1(x) = \{x\} \cup S_1(x)$, the matrix $2\Gamma(x)$ has entry $d_x$ at $(x, x)$, entry $-1$ at $(x, y)$ and $(y, x)$ for $y \in S_1(x)$, and entry $1$ at $(y, y)$ for $y \in S_1(x)$, with all other entries zero. Writing $w_{uv} := 1$ if $u \sim v$ and~$0$ otherwise, the non-trivial blocks of $4\Gamma_2(x)$ with respect to the partition $\{x\} \cup S_1(x) \cup S_2(x)$ are:
\begin{enumerate}
    \item the $(x, x)$ entry: $3d_x + d_x^2$.
    \item the $(x, S_1(x))$ row: entry $-3 - d_x - d_{y_i}^+$ for $y_i \in S_1(x)$.
    \item the $(S_1(x), S_1(x))$ block: diagonal entries $5 - d_x + 3d_{y_i}^+ + 4d_{y_i}^0$ and off-diagonal entries $2 - 4w_{y_i y_j}$.
    \item the $(x, S_2(x))$ row: entry $d_{z_k}^-$ for $z_k \in S_2(x)$.
    \item the $(S_1(x), S_2(x))$ block: entry $-2w_{y_i z_k}$ for $y_i \in S_1(x)$ and $z_k \in S_2(x)$.
    \item the $(S_2(x), S_2(x))$ block: diagonal matrix with entries $d_{z_k}^-$.
\end{enumerate}
Computing $\mathcal{K}_{G,x}(\mathcal{N})$ is equivalent to the semidefinite program of maximizing~$K$ subject to $\Gamma_2(x) - \frac{1}{\mathcal{N}} L_G(x)^{\mathsf{T}} L_G(x) \ge K\Gamma(x)$.

Let $a(x) := \frac{1}{d_x} \sum_{y \in S_1(x)} d_y^+$ denote the average out-degree of $S_1(x)$. Sylvester's criterion applied to the principal minors yields the upper bound~\cite{CushingLiuPeyerimhoff:20}
\begin{equation}
\label{eq:curv-upper-bound}
    \mathcal{K}_{G,x}(\mathcal{N}) \le \mathcal{K}_\infty^0(x) - \frac{2d_x}{\mathcal{N}},
    \qquad \text{where }
    \mathcal{K}_\infty^0(x) := \frac{3 + d_x - a(x)}{2}.
\end{equation}
On the $N$-regular $1$-skeleton of a simple $N$-polytope ($d_x = N$), the upper bound at $\mathcal{N} = \infty$ becomes
\begin{equation}
\label{eq:simple-upper-bound}
    \mathcal{K}_{G,x}(\infty) \le \frac{3 + N - a(x)}{2}.
\end{equation}
A vertex~$x$ is \emph{$\infty$-curvature sharp} if equality holds in~\eqref{eq:simple-upper-bound}. By the work of Cushing, Liu, and Peyerimhoff~\cite{CushingLiuPeyerimhoff:20}, if a vertex~$x$ is $\infty$-curvature sharp, then $G$ is \emph{$S_1$-out regular} at~$x$, meaning that $d_y^+$ takes the same value for every $y \in S_1(x)$. The converse fails in general, as illustrated by $C_6 \times K_2$ in \cref{fig:two-ball-comparison}.

\subsection{The discrete Bonnet--Myers theorem}
\label{subsec:discrete-bm}

By the discrete Bonnet--Myers theorem of Liu, M\"unch, and Peyerimhoff~\cite[Corollary~2.2]{LiuMunchPeyerimhoff:18}, if a connected, locally finite graph~$G$ satisfies $\CD(K, \infty)$ globally with $K > 0$ and has finite maximal vertex degree $\Deg_{\max}(G) = \sup_{x \in V} d_x$, then $G$ is finite and its combinatorial diameter $\Delta(G) := \sup_{x, y \in V} d(x, y)$ satisfies
\begin{equation}
\label{eq:discrete-bm-general}
    \Delta(G) \le \frac{2\,\Deg_{\max}(G)}{K}.
\end{equation}
When $G$ is the $1$-skeleton of a simple convex $N$-polytope ($\Deg_{\max}(G) = N$), inequality~\eqref{eq:discrete-bm-general} specializes to $\Delta(G) \le 2N/\kappa$, where $\kappa := \min_{x \in V} \mathcal{K}_{G,x}(\infty)$. Table~\ref{tab:discrete-metrics} collects the associated metrics and bounds.

\begin{table}[htbp]
\centering
\caption{Combinatorial metrics and discrete Bonnet--Myers bounds.}
\label{tab:discrete-metrics}
\begin{tabular}{@{}lll@{}}
\toprule
\textbf{Quantity} & \textbf{Notation} & \textbf{Definition / Bound} \\
\midrule
Combinatorial distance & $d(x, y)$ & Shortest-path edge count \\
Combinatorial diameter & $\Delta(G)$ & $\sup_{x, y \in V} d(x, y)$ \\
Resistance metric & $\rho(x, y)$ & $\sup\{f(y) - f(x) \mid \|\Gamma(f)\|_\infty \le 1\}$ \\
General Bonnet--Myers bound & $\Delta(G)$ & $\le 2\,\Deg_{\max}(G)/K$ \\
Simple $N$-polytope bound & $\Delta(G)$ & $\le 2N/\kappa$ \\
\bottomrule
\end{tabular}
\end{table}

\subsection{Positive-curvature examples: simplices and hypercubes}
\label{subsec:positive-examples}

Highly symmetric simple convex $N$-polytopes achieve strictly positive discrete Bakry--\'Emery curvature and are $\infty$-curvature sharp.

\begin{example}[$1$-simplex $K_2$ and $N$-simplex $K_{N+1}$]
\label{ex:simplices-discrete}
The $1$-skeleton of the $N$-simplex ($N \ge 1$) is the complete graph $K_{N+1}$, which is $N$-regular. At any vertex~$x$, the $1$-sphere $S_1(x)$ contains all remaining $N$ vertices, so $S_2(x)$ is empty and $d_y^+ = 0$ for every $y \in S_1(x)$. Thus $K_{N+1}$ has $a(x) = 0$ and attains equality in~\eqref{eq:simple-upper-bound}~\cite{CushingLiuPeyerimhoff:20}:
\begin{equation*}
    \kappa_{K_{N+1}} = \frac{N + 3}{2} > 0.
\end{equation*}
In particular, $\kappa_{K_2} = 2$ for the $1$-simplex $K_2$. Applying~\eqref{eq:discrete-bm-general} gives $\Delta(K_{N+1}) \le 4N/(N + 3)$, which is exact for $N = 1$ ($\Delta(K_2) = 1$) and converges to~$4$ as $N \to \infty$ (while the true diameter is~$1$).
\end{example}

\begin{example}[$N$-dimensional hypercube $Q_N$]
\label{ex:hypercube-discrete}
The $1$-skeleton of the $N$-dimensional hypercube is the $N$-fold Cartesian product $Q_N = K_2 \times \dots \times K_2$, which has $2^N$ vertices and degree $d_x = N$.
By the Cartesian product formula for discrete Bakry--\'Emery curvature~\cite{CushingLiuPeyerimhoff:20}, the $\mathcal{N} = \infty$ curvature of a product graph equals the minimum of the factor curvatures:
\begin{equation}
\label{eq:cartesian-curv}
    \kappa_{G_1 \times G_2} = \min(\kappa_{G_1}, \kappa_{G_2}).
\end{equation}
Since $\kappa_{K_2} = 2$, formula~\eqref{eq:cartesian-curv} yields $\kappa_{Q_N} = 2$. In particular, every neighbor $y \in S_1(x)$ has out-degree $d_y^+ = N - 1$, so $a(x) = N - 1$ and $\kappa_{Q_N} = 2$ attains the upper bound $(3 + N - (N - 1))/2 = 2$ in~\eqref{eq:simple-upper-bound}.
The Bonnet--Myers bound~\eqref{eq:discrete-bm-general} gives $\Delta(Q_N) \le 2N/2 = N$, matching the true diameter $\Delta(Q_N) = N$ with equality in every dimension.
\end{example}

Table~\ref{tab:polytope-curvature} summarizes these positive-curvature families.

\begin{table}[htbp]
\centering
\caption{Discrete Bakry--\'Emery curvature and Bonnet--Myers bounds for symmetric simple $N$-polytopes.}
\label{tab:polytope-curvature}
\footnotesize
\setlength{\tabcolsep}{4pt}
\begin{tabular}{@{}lccccc@{}}
\toprule
\textbf{Polytope family} & \textbf{Deg.\ $d_x$} & \textbf{Out-deg.\ $a(x)$} & \textbf{Curv.\ $\kappa$} & \textbf{$\Delta(G)$} & \textbf{Bound $2N/\kappa$} \\
\midrule
$1$-simplex ($K_2$) & $1$ & $0$ & $2$ & $1$ & $1$ \\
$N$-simplex ($K_{N+1}$) & $N$ & $0$ & $(N + 3)/2$ & $1$ & $4N/(N + 3)$ \\
Hypercube ($Q_N$) & $N$ & $N - 1$ & $2$ & $N$ & $N$ \\
\bottomrule
\end{tabular}
\end{table}

\subsection{Counterexamples with vanishing curvature in every dimension \texorpdfstring{$N \ge 3$}{N >= 3}}
\label{subsec:zero-curvature-family}

In contrast to simplices and hypercubes, arbitrary simple finite convex $N$-polytopes do not universally admit a strictly positive discrete Bakry--\'Emery curvature bound.

\begin{theorem}[Simple convex $N$-polytopes with zero Bakry--\'Emery curvature]
\label{thm:zero-be-polytope}
Given integers $N \ge 3$ and $k \ge 6$, there exists a simple finite convex $N$-polytope whose unweighted $1$-skeleton~$G_N$ has discrete Bakry--\'Emery curvature $\kappa_{G_N} = 0$.
\end{theorem}

\begin{proof}
A convex $k$-gon is a simple convex $2$-polytope whose $1$-skeleton is the cycle graph~$C_k$. Because $k \ge 6$, every vertex of~$C_k$ has local $2$-ball isomorphic to the infinite path~$\mathbf{Z}$, so the discrete Bakry--\'Emery curvature of~$C_k$ at $\mathcal{N} = \infty$ is $\kappa_{C_k} = 0$~\cite{CushingLiuPeyerimhoff:20}.
The $1$-simplex is a simple convex $1$-polytope with $1$-skeleton~$K_2$ and curvature $\kappa_{K_2} = 2$ (\cref{ex:simplices-discrete}).

Because the Cartesian product of a simple $p$-polytope and a simple $q$-polytope is a simple $(p + q)$-polytope, taking the Cartesian product of a convex $k$-gon with $N - 2$ copies of the $1$-simplex produces a simple finite convex $N$-polytope (a $k$-gonal prism when $N = 3$, and the product of a $k$-gon with an $(N - 2)$-dimensional hypercube for $N \ge 4$).
Its $1$-skeleton is the $N$-regular Cartesian product graph
\begin{equation*}
    G_N := C_k \times \underbrace{K_2 \times \dots \times K_2}_{N - 2 \text{ times}}.
\end{equation*}
Applying the Cartesian product formula~\eqref{eq:cartesian-curv} iteratively~\cite{CushingLiuPeyerimhoff:20} gives
\begin{equation*}
    \kappa_{G_N} = \min(\kappa_{C_k}, \kappa_{K_2}, \dots, \kappa_{K_2}) = \min(0, 2, \dots, 2) = 0.
\end{equation*}
Hence $G_N$ does not satisfy $\CD(K, \infty)$ for any $K > 0$.
\end{proof}

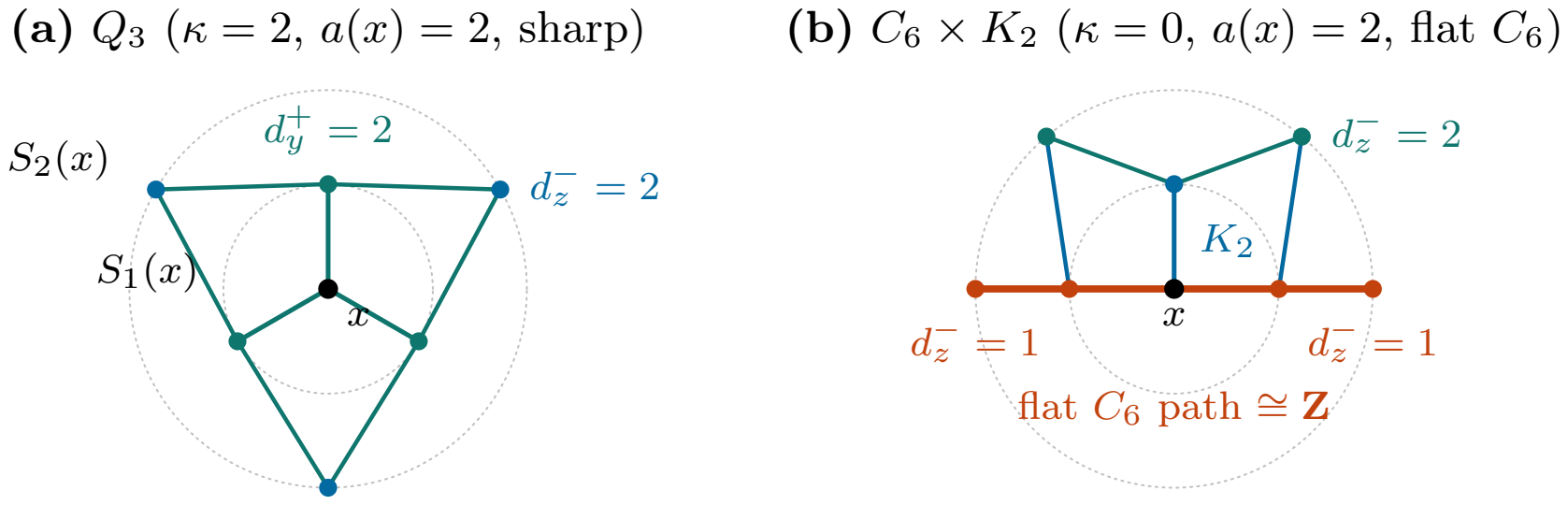
\begin{figure}[htbp]
\centering
\begin{tikzpicture}[>=Stealth, font=\footnotesize, line cap=round, line join=round, scale=0.95]
  \begin{scope}[shift={(-3.15, 0)}]
    \node[anchor=center] at (0, 1.92) {\textbf{(a)} $Q_3$ ($\kappa=2$, $a(x)=2$, sharp)};
    \draw[draw opacity=0.24, densely dotted] (0,0) circle (0.78);
    \draw[draw opacity=0.24, densely dotted] (0,0) circle (1.48);
    \draw[figteal, line width=0.95pt] (0,0) -- (0.000,0.780);
    \draw[figteal, line width=0.95pt] (0,0) -- (-0.675,-0.390);
    \draw[figteal, line width=0.95pt] (0,0) -- (0.675,-0.390);
    \draw[figteal, line width=0.85pt] (0.000,0.780) -- (-1.282,0.740);
    \draw[figteal, line width=0.85pt] (0.000,0.780) -- (1.282,0.740);
    \draw[figteal, line width=0.85pt] (-0.675,-0.390) -- (0.000,-1.480);
    \draw[figteal, line width=0.85pt] (-0.675,-0.390) -- (-1.282,0.740);
    \draw[figteal, line width=0.85pt] (0.675,-0.390) -- (1.282,0.740);
    \draw[figteal, line width=0.85pt] (0.675,-0.390) -- (0.000,-1.480);
    \fill (0,0) circle (2.1pt) node[below right, font=\scriptsize] {$x$};
    \fill[figteal] (0.000,0.780) circle (1.9pt);
    \fill[figteal] (-0.675,-0.390) circle (1.9pt);
    \fill[figteal] (0.675,-0.390) circle (1.9pt);
    \fill[figblue] (-1.282,0.740) circle (1.9pt);
    \fill[figblue] (0.000,-1.480) circle (1.9pt);
    \fill[figblue] (1.282,0.740) circle (1.9pt);
    \node[above, figteal, font=\scriptsize] at (0.000,0.860) {$d_y^+=2$};
    \node[right, figblue, font=\scriptsize] at (1.360,0.780) {$d_z^-=2$};
    \node[left, draw opacity=0.65, font=\scriptsize] at (-1.48,0.96) {$S_2(x)$};
    \node[left, draw opacity=0.65, font=\scriptsize] at (-0.82,0.12) {$S_1(x)$};
  \end{scope}
  \begin{scope}[shift={(3.15, 0)}]
    \node[anchor=center] at (0, 1.92) {\textbf{(b)} $C_6 \times K_2$ ($\kappa=0$, $a(x)=2$, flat $C_6$)};
    \draw[draw opacity=0.24, densely dotted] (0,0) circle (0.78);
    \draw[draw opacity=0.24, densely dotted] (0,0) circle (1.48);
    \draw[figblue, line width=0.95pt] (0,0) -- (0.000,0.780);
    \draw[figblue, line width=0.85pt] (-0.780,0.000) -- (-0.951,1.134);
    \draw[figblue, line width=0.85pt] (0.780,0.000) -- (0.951,1.134);
    \draw[figteal, line width=0.85pt] (0.000,0.780) -- (-0.951,1.134);
    \draw[figteal, line width=0.85pt] (0.000,0.780) -- (0.951,1.134);
    \draw[figcoral, line width=1.45pt] (-1.480,0.000) -- (-0.780,0.000) -- (0,0) -- (0.780,0.000) -- (1.480,0.000);
    \fill (0,0) circle (2.1pt) node[below, font=\scriptsize] {$x$};
    \fill[figcoral] (-0.780,0.000) circle (1.9pt);
    \fill[figcoral] (0.780,0.000) circle (1.9pt);
    \fill[figcoral] (-1.480,0.000) circle (1.9pt);
    \fill[figcoral] (1.480,0.000) circle (1.9pt);
    \fill[figblue] (0.000,0.780) circle (1.9pt);
    \fill[figteal] (-0.951,1.134) circle (1.9pt);
    \fill[figteal] (0.951,1.134) circle (1.9pt);
    \node[below, figcoral, font=\scriptsize] at (-1.480,-0.080) {$d_z^-=1$};
    \node[below, figcoral, font=\scriptsize] at (1.480,-0.080) {$d_z^-=1$};
    \node[right, figteal, font=\scriptsize] at (1.031,1.174) {$d_z^-=2$};
    \node[below, figcoral, font=\scriptsize] at (0,-0.62) {flat $C_6$ path $\cong \mathbf{Z}$};
    \node[right, figblue, font=\scriptsize] at (0.05,0.36) {$K_2$};
  \end{scope}
\end{tikzpicture}
\caption{Rooted $2$-balls $B_2(x) = \{x\} \cup S_1(x) \cup S_2(x)$ for two $3$-regular, $S_1$-out regular polytopal graphs sharing $a(x) = 2$. \textbf{(a)}~In $Q_3$, every $z \in S_2(x)$ has $d_z^- = 2$, yielding sharp curvature $\kappa = 2$. \textbf{(b)}~In $C_6 \times K_2$, the highlighted $C_6$ path isomorphic to~$\mathbf{Z}$ leaves two vertices with $d_z^- = 1$, forcing $\kappa = 0$.}
\label{fig:two-ball-comparison}
\end{figure}

Notice that for a $3$-regular graph ($N = 3$), the local upper bound~\eqref{eq:simple-upper-bound} permits positive curvature whenever $a(x) < 6$.
Indeed, $C_6 \times K_2$ is $S_1$-out regular with the same local parameters ($d_x = 3$, $a(x) = 2$) as the cube~$Q_3$, yet its flat cycle factor~$C_6$ prevents $B_2(x)$ from closing short $4$-cycles and forces $\kappa = 0$ (\cref{fig:two-ball-comparison}).

\subsection{Local topological expansion and weak transport inequalities}
\label{subsec:expansion-transport}

More generally, the upper bound $\kappa \le (3 + N - a(x))/2$ in~\eqref{eq:simple-upper-bound} shows that curvature decreases linearly as the average out-degree $a(x)$ increases.
In simple $N$-polytopes with elongated local geometry or low girth, aggressive expansion from $S_1(x)$ into $S_2(x)$ can produce $a(x) > N + 3$, forcing $\kappa < 0$.
Structural bottlenecks reinforce this effect: let the \emph{punctured $2$-ball} $\tilde{B}_2(x)$ be the subgraph of $B_2(x)$ obtained by deleting~$x$ and all edges incident to~$x$.
As shown by Cushing, Liu, and Peyerimhoff~\cite{CushingLiuPeyerimhoff:20}, whenever $\tilde{B}_2(x)$ has more than one connected component, the curvature $\mathcal{K}_{G,x}(\infty)$ is strictly negative.
Although Balinski's theorem~\cite{Balinski:61} guarantees that the $1$-skeleton of an $N$-polytope is $N$-vertex-connected, local bottlenecks where $S_1(x)$ fails to be tightly linked through $S_2(x)$ still generate non-positive curvature.

The vanishing or negativity of discrete curvature also obstructs discrete entropic transport inequalities on the combinatorial graph. In the discrete weak transport framework of Fathi and Shu~\cite{FathiShu:18}, one replaces continuous $W_2$-geodesics on the space of probability measures $\mathcal{P}(V)$ with binomial interpolations $\{\nu_t^\pi\}_{t \in [0, 1]}$ along graph geodesics $\Gamma(x, y)$:
\begin{equation*}
    \nu_t^{x, y}(z) := \binom{d(x, y)}{d(x, z)} t^{d(x, z)}(1 - t)^{d(y, z)} \frac{|\Gamma(x, z, y)|}{|\Gamma(x, y)|}
\end{equation*}
for vertices~$z$ lying on a geodesic between~$x$ and~$y$, where $\Gamma(x, z, y)$ denotes the set of geodesics from~$x$ to~$y$ passing through~$z$.
Displacement convexity of the relative entropy $H(\nu \mid \mu) := \sum_{x \in V} \nu(x) \log(\nu(x)/\mu(x))$ along such paths takes the form
\begin{equation*}
    H(\nu_t^\pi \mid \mu) \le (1 - t)H(\nu_0 \mid \mu) + t H(\nu_1 \mid \mu) - C t(1 - t)\bigl(I_2(\pi) + \bar{I}_2(\pi)\bigr),
\end{equation*}
where, for a coupling $\pi(x, y) = \nu_0(x) p(x, y)$, the directional variance functional associated with the weak transport cost~$\tilde{W}_2$ is
\begin{equation*}
    I_2(\pi) := \sum_{x \in V} \left(\sum_{y \in V} d(x, y) p(x, y)\right)^2 \nu_0(x),
\end{equation*}
and $\bar{I}_2(\pi)$ is the reverse-direction analogue~\cite{FathiShu:18}.
Obtaining a uniform constant $C > 0$ for displacement convexity or for the modified logarithmic Sobolev inequality via the Hamilton--Jacobi inf-convolution operator
\begin{equation*}
    \tilde{Q}_t f(x) := \inf_{p \in \mathcal{P}(V)} \left\{ \int f\,dp + \frac{1}{2t}\left(\int d(x, y)\,p(dy)\right)^2 \right\}
\end{equation*}
requires positive discrete curvature (as on the hypercube~$Q_N$, where $C = 1/2$).
Along the family~$G_N$ in \cref{thm:zero-be-polytope} as $k \to \infty$, the vanishing curvature $\kappa_{G_N} = 0$ and unbounded combinatorial diameter preclude a uniform positive constant~$C$ independent of the facet count.

\appendix

\section{Logical chain from spherical geometry to functional inequalities}
\label{app:logical-chain}

We summarize below the two parallel chains of implications established in Sections~\ref{sec:hessian}--\ref{sec:magnetic-flow} for a convex $N$-polytope ($N \ge 3$) radially projected onto~$S^{N-1}$, with skeleton $\mathcal{S} \subset S^{N-1}$ (either the $1$-skeleton~$G$ or the $(N - 2)$-skeleton~$\mathcal{S}_{N-2}$), squared distance potential $V(x) = \frac{1}{2} d(x, \mathcal{S})^2$, and $R_{\max} = \max_{x \in S^{N-1}} d(x, \mathcal{S}) < \pi/2$:

\begin{enumerate}
    \item \emph{Pointwise Bakry--\'Emery curvature on the regular locus.} By \cref{lem:face-hessian}, on the open dense set $S^{N-1} \setminus \Cut(\mathcal{S})$ we have $\Ric_V = \Ric + \nabla^2 V \ge \rho g$ with $\rho := (N - 2) - R_{\max} \tan R_{\max}$.
    This lower bound is strictly positive if and only if $R_{\max} \tan R_{\max} < N - 2$. Because $V$ has a concave distributional kink along $\Cut(\mathcal{S})$ (\cref{rem:cut-locus-kink}), smooth global Bakry--\'Emery criteria (see Otto and Villani~\cite[Theorem~2]{OttoVillani:00}) do not apply directly to $\Psi = V$.
    \item \emph{Global continuous $\LSI$ via Holley--Stroock perturbation.} Writing the normalized measure as $d\nu = e^{-\psi}\,d\nu_0$, where $d\nu_0 = e^{-\Psi}\,d\Vol$ is the uniform measure on~$S^{N-1}$ ($\Psi \equiv \log\Vol(S^{N-1}) \in C^2$, $\nabla^2\Psi + \Ric = (N - 2)g$) and $\psi \in L^\infty(S^{N-1})$ has $\osc(\psi) = R_{\max}^2/2$, the Bakry--\'Emery theorem~\cite{BakryEmery:85} for~$S^{N-1}$ and the Holley--Stroock lemma~\cite{HolleyStroock:87} yield global $\LSI(\tilde{\rho})$ with $\tilde{\rho} = (N - 2)e^{-R_{\max}^2/2} > 0$ (\cref{thm:global-lsi}).
    \item \emph{Equivalence with hypercontractivity.} By Gross's theorem~\cite{Gross:75}, global $\LSI(\tilde{\rho})$ is equivalent to hypercontractivity of the associated diffusion semigroup on~$S^{N-1}$.
    \item \emph{Talagrand's transportation inequality.} By the bounded-perturbation result of Otto and Villani~\cite[Corollary~2.2]{OttoVillani:00} (derived from their Theorems~1 and~2 via the Holley--Stroock lemma), $d\nu$ satisfies Talagrand's quadratic inequality $W_2(\mu, \nu)^2 \le \frac{2}{\tilde{\rho}} H(\mu \mid \nu)$ for all probability measures~$\mu$ on~$S^{N-1}$.
\end{enumerate}

\end{document}